\documentclass[reqno]{amsart}
\usepackage[T1]{fontenc}
\usepackage{amssymb}
\usepackage{microtype}
\usepackage{mathrsfs}
\usepackage{enumitem}
\usepackage[colorlinks=true,linkcolor=red,citecolor=blue,urlcolor=blue]{hyperref}

\hypersetup{
  pdftitle={Sharp Arakelov Inequalities and Ball Uniformization},
  pdfsubject={Sharp Arakelov inequalities and complex ball uniformization},
  pdfkeywords={Arakelov inequality, Higgs bundle, variation of Hodge structure, Miyaoka--Yau equality, ball uniformization}
}

\allowdisplaybreaks[1]
\numberwithin{equation}{section}

\newtheorem{theorem}{Theorem}[section]
\newtheorem{proposition}[theorem]{Proposition}
\newtheorem{lemma}[theorem]{Lemma}
\newtheorem{corollary}[theorem]{Corollary}
\theoremstyle{definition}
\newtheorem{definition}[theorem]{Definition}

\theoremstyle{remark}
\newtheorem{remark}[theorem]{Remark}

\DeclareMathOperator{\Sym}{Sym}
\DeclareMathOperator{\rk}{rk}
\DeclareMathOperator{\Gr}{Gr}
\DeclareMathOperator{\ch}{ch}
\DeclareMathOperator{\codim}{codim}
\DeclareMathOperator{\vol}{vol}

\newcommand{\cB}{\mathcal B}
\newcommand{\cE}{\mathcal E}
\newcommand{\cF}{\mathcal F}
\newcommand{\cG}{\mathcal G}
\newcommand{\cH}{\mathcal H}
\newcommand{\cL}{\mathcal L}
\newcommand{\cM}{\mathcal M}
\newcommand{\cN}{\mathcal N}
\newcommand{\cS}{\mathcal S}
\newcommand{\cU}{\mathcal U}
\newcommand{\cO}{\mathcal O}
\newcommand{\cV}{\mathbb V}
\newcommand{\bbB}{\mathbb B}

\title[Sharp Arakelov type Inequalities and Ball Uniformization]
{Sharp Arakelov Inequalities and Ball Uniformization}
\author{Wan-Yuan Xu}
\date{}
\address{Department of Mathematics, Shanghai Normal University, Shanghai, 200234, P.\ R.\ China}
\email{wanyuanxu@shnu.edu.cn}


\begin{document}

\begin{abstract}
In this paper, we establish a sharp Arakelov inequality for rank-one Hodge sheaves arising from Viehweg-Zuo type constructions over smooth projective log pairs \((S,D)\) with \(K_S+D\) nef. Writing \(b=\dim S\), we prove
\[
c_1(L)(K_S+D)^{b-1}
\leq \frac{N}{b+1}(K_S+D)^b,
\]
where \(N\) bounds the length of the Higgs subsystem generated by \(L\). The proof uses the Hilbert function of the graded algebra generated by the Higgs field. The coefficient is optimal and is attained by ball-uniformizing variations.

When $b\geq2$, $N>0$ and $K_S+D$ is ample, equality
implies the logarithmic Miyaoka--Yau equality and forces
$D=\varnothing$ and $S$ to be a compact complex ball quotient. 
Under suitable birational hypotheses, equality in the nef and big case implies that $S\setminus D$ is a finite-volume complex ball quotient.
For weight-one variations, the inequality relates the Arakelov slope
to the length of the Higgs field induced on the determinant of the highest
Hodge bundle. The simultaneous slope and length equalities give a
numerical criterion for compact ball uniformization.

For families semistable in codimension one, we establish the corresponding
Arakelov inequalities for pluricanonical direct images.
When $b\geq2$ and $K_S+D$ is ample, equality for a
nonzero coherent subsheaf of a pluricanonical direct image
implies compact ball uniformization and determines the
numerical class of its determinant. We also obtain refined
canonical class and volume inequalities.
\end{abstract} 
\maketitle

\section{Introduction}
Let $f:X\to S$ be a surjective projective morphism
between smooth complex varieties. Arakelov inequalities
bound the degrees or slopes of Hodge-theoretic sheaves
associated with $f$ in terms of the logarithmic canonical
class of the base. Such inequalities play an important role in understanding the variation and rigidity of algebraic families.

\subsection{Main results}

Let $(S,D)$ be a smooth projective log pair of dimension $b\geq1$
with reduced simple normal crossing boundary. Put $H:=K_S+D$.

Let $L$ be a torsion-free rank-one Hodge subsheaf and let $\ell(\cV)$ be the Hodge length
in the setting of Section~\ref{sec:hodge-setup}.
Let
$\cL=\bigoplus_{p=0}^{m}L^p$ be the Higgs subsystem generated by $L$,
where $m$ is maximal with $L^m\neq0$. Put $e:=\rk L^1$.

Our first result is the following sharp Arakelov type inequality.

\begin{theorem}\label{thm:intro-main}
Assume that $H$ is nef. Then for every integer $N\geq m$,
\begin{equation}\label{eq:intro-universal}
c_1(L)H^{b-1}
\leq
\frac{N}{b+1}H^b.
\end{equation}
\end{theorem}

In particular, one may take $N=\ell(\cV)$, since
$m\leq\ell(\cV)$. The use of the length $m$ of the generated
subsystem will be important for the application to weight-one
variations in Section~\ref{sec:weight-one}.

\begin{theorem}
\label{thm:intro-equality}
Assume $b\geq2$, the hypotheses of
Theorem~\ref{thm:intro-main}, and in addition that $H$ is ample. Let
$N\geq\max\{1,m\}$ and suppose
\begin{equation}\label{eq:intro-equality}
 c_1(L)H^{b-1}
 =
 \frac{N}{b+1}H^b.
\end{equation}
Then
\[
 m=N,\qquad e=b,\qquad
 \rk L^p=\binom{b+p-1}{p}
 \quad(0\leq p\leq N),
\]
and
\begin{equation}\label{eq:intro-MY}
 \left(
 2(b+1)c_2(\Omega_S^1(\log D))
 -
 b\,c_1(\Omega_S^1(\log D))^2
 \right)H^{b-2}=0.
\end{equation}
\end{theorem}

\begin{corollary}\label{cor:intro-ball}
Under the hypotheses of Theorem~\ref{thm:intro-equality},
$D=\varnothing$, and hence
\[
 S\simeq\bbB^b/\Gamma
\]
for a torsion-free cocompact lattice $\Gamma\subset PU(b,1)$,
where $\bbB^b$ is the complex unit ball and $PU(b,1)$ is its
holomorphic isometry group.
In particular, $S$ is a smooth compact ball quotient.
\end{corollary}

For the monodromy statement, let $\mathbb M$ denote the polarized
complex variation arising from the equality subsystem, and let
$\rho_{\mathbb M}$ be its monodromy representation. Put
$R_N:=\binom{b+N}{b}$.
Here $\rho_{\rm unif}:\pi_1(S)\simeq\Gamma\to PU(b,1)$ is the
ball-uniformizing monodromy, $\rho_N:PU(b,1)\to PGL_{R_N}(\mathbb C)$
is the projective representation obtained from the
$N$-th symmetric power of the dual standard
representation of $SU(b,1)$, and
$\mathbb P\rho_{\mathbb M}:\pi_1(S)\to PGL_{R_N}(\mathbb C)$ denotes
the projectivization of $\rho_{\mathbb M}$.

\begin{corollary}
\label{cor:intro-projective-monodromy}
Under the hypotheses of Corollary~\ref{cor:intro-ball}, the projective
monodromy of $\mathbb M$ on $S$ is the $N$-th symmetric power of the
ball-uniformizing monodromy:
\begin{equation}\label{eq:intro-projective-monodromy}
 \mathbb P\rho_{\mathbb M}
 \simeq
 \rho_N\circ\rho_{\rm unif}.
\end{equation}
\end{corollary}

See Section~\ref{sec:projective-monodromy} for the proof.

We next treat nef and big $H$ when the equality holds.

\begin{theorem}
\label{thm:intro-nefbig-ball}
Assume $b\geq3$, the hypotheses of Theorem~\ref{thm:intro-main}, and
$N\geq\max\{1,m\}$. Suppose that equality holds in
\eqref{eq:intro-equality}.  Assume moreover that $H$ is
semiample and that its associated birational contraction
\[
 \phi:S\longrightarrow X
\]
has the following properties:
\begin{enumerate}[label=\textup{(\roman*)}]
\item $X$ is normal and projective, $K_X$ is $\mathbb Q$-Cartier and ample, and
\[
 K_S+D=\phi^*K_X
\]
as $\mathbb Q$-divisors;
\item $D=\operatorname{Exc}(\phi)_{\rm red}$,
$\phi(D)=X_{\rm sing}$ is finite, and
\[
 \phi:S\setminus D\xrightarrow{\sim}X_{\rm reg}.
\]
\end{enumerate}
Then
\[
 S\setminus D\simeq\bbB^b/\Gamma
\]
for a torsion-free lattice $\Gamma\subset PU(b,1)$, and
$X$ is the Baily--Borel--Mok compactification of this ball quotient.
\end{theorem}

\subsection{Idea of the proof}

At the generic point $\eta$ of $S$, Higgs integrability identifies
$\bigoplus_p L^p_\eta$, after choosing a generator of $L_\eta$, with a
quotient of the symmetric algebra of $T_S(-\log D)_\eta$ over $\mathbb C(S)$. Thus
\[
\bigl(\rk L^0,\rk L^1,\ldots,\rk L^m\bigr)
\]
is the Hilbert function of a standard graded algebra.
Put
$$
 r_p:=\rk L^p,\qquad R:=\sum_{p=0}^{m}r_p,
 \qquad e:=r_1.
$$
When $H$ is nef and big, semistability of $\Omega_S^1(\log D)$ with respect
to $H^{b-1}$ gives
\[
 c_1(L)H^{b-1}
 \leq
 \frac1b\frac{\sum p\,r_p}{R}H^b
 +
 \frac{c_1(\cL)H^{b-1}}{R},
 \qquad
 c_1(\cL)H^{b-1}\leq0.
\]
The Hilbert function $(r_p)$ of the generic Higgs algebra satisfies
\[
 \frac{\sum p\,r_p}{\sum r_p}\leq\frac{em}{e+1}.
\]
Since $e\leq b$ and $m\leq N$, the inequality follows. When $H$ is nef but not big,
Campana--P\u{a}un's generic semipositivity and
Lemma~\ref{lem:CI-hodge-negativity} give the same bound.
Symmetric powers of ball-uniformizing variations attain the coefficient; see
Remark~\ref{rem:sharpness}.

The pseudo-effectivity of the dual determinant of the generated Higgs
subsystem also gives an Arakelov inequality for movable curve classes;
see Section~\ref{sec:movable}.

The equality case reveals a stronger rigidity phenomenon.
In Section~\ref{sec:equality},
Proposition~\ref{prop:equality} shows that equality throughout
the numerical estimates forces the generic Higgs algebra to be
the full truncated polynomial algebra in $b$ variables, with
$m=N$. At the same time, all slope defects vanish and the
generated Higgs subsystem has zero $H$-degree.
When $H$ is ample, the iterated Higgs maps consequently identify
the reflexive graded pieces with
$\overline L\otimes\Sym^p T_S(-\log D)$.

To pass from this algebraic description to a global
Hodge-theoretic one, we establish a degree-zero splitting
and boundary-removal argument for logarithmic Higgs subsystems
(Lemmas~\ref{lem:boundary-flat-splitting}
and~\ref{lem:boundary-removal}).
This identifies the equality subsystem with the canonical
logarithmic Higgs bundle of a polarized complex variation on
$S\setminus D$ having zero parabolic weights, and realizes it,
up to a line bundle twist, as a symmetric power of the dual
uniformizing Higgs bundle
(Lemma~\ref{lem:symmetric-higgs}).
The resulting Chern-class vanishings, combined with the
discriminant formula for symmetric powers
(Lemma~\ref{lem:chern}), yield the logarithmic
Miyaoka--Yau equality.

The symmetric-power structure also controls the nilpotent
Higgs residues. Mochizuki's constancy theorem for weight
filtrations forces the components of $D$ to be disjoint.
Together with the stability of the uniformizing Higgs bundle
(Lemma~\ref{lem:uniformizing}), this allows us to apply
Deng's uniformization theorem.
Adjunction and the ampleness of $H$ then exclude a nonempty
boundary, proving Corollary~\ref{cor:intro-ball}.
The symmetric-power identification further determines the
projective monodromy of the equality variation via the compact
nonabelian Hodge correspondence; see
Section~\ref{sec:projective-monodromy}.

The nef and big equality case is treated in
Section~\ref{sec:canonical-model-equality}.
Here the divisorial defects need not vanish, but they have
zero $H$-degree. Under the contraction hypotheses of
Theorem~\ref{thm:intro-nefbig-ball}, these defects are
supported on the exceptional boundary
(Lemma~\ref{lem:exceptional-defects}).
We recover the symmetric-power structure on the regular
locus of the canonical model by reflexive descent
(Proposition~\ref{prop:reflexive-descent}) and establish
the required Chern-class vanishings on complete-intersection
surfaces avoiding its isolated singularities
(Lemma~\ref{lem:surface-flatness}).
The same discriminant formula then yields the
Miyaoka--Yau equality required for Cadorel's
uniformization theorem.
\subsection{Applications}

For a torsion-free coherent sheaf $W$ on $S$, write
$\mu_H(W):=c_1(W)H^{b-1}/\rk W$.
For a polarized complex variation of Hodge structure of type
$(1,0),(0,1)$ on $S\setminus D$ with unipotent local monodromies, let
$h=\rk\cE^{1,0}$ and $h'=\rk\cE^{0,1}$ be its positive Hodge ranks, and let
$\zeta$ be the length of the Higgs subsystem generated by
$\det\cE^{1,0}$ in the $h$-th exterior power. If $H$ is nef and big,
Proposition~\ref{prop:weight-one-length} gives
\[
 \frac{hh'}{h+h'}\bigl(\mu_H(\cE^{1,0})-\mu_H(\cE^{0,1})\bigr)
 \leq \frac{\zeta}{b+1}H^b.
\]
Under the Arakelov equality, this yields the length inequality of
M\"oller--Viehweg--Zuo and Costantini--Greb--Tamborini
\cite{MoellerViehwegZuo,CostantiniGrebTamborini} without assuming
stability of the symmetric powers of the logarithmic cotangent bundle.
The simultaneous slope and length equalities give the sharp equality
for $\det\cE^{1,0}$. In the ample case,
Corollary~\ref{cor:weight-one-ball} gives compact ball uniformization
when $b\geq2$.
Theorem~\ref{thm:weight-one-canonical} treats the compact canonical
models occurring in \cite[Theorem~1.1]{CostantiniGrebTamborini}.

We apply the sharp Arakelov inequality to pluricanonical direct images
of families semistable in codimension one. Let $v_f$ be the generic rank
of the Kodaira--Spencer map of $f$.

For a general point $s\in S\setminus D$, let $F=X_s$
and let $\ell_f$ be the largest integer $p\geq0$
for which the iterated Kodaira--Spencer map
\[
 \Sym^p T_{S,s}\longrightarrow H^p(F,\bigwedge^p T_F)
\]
induced by the Kodaira--Spencer map and the cup and exterior products
is nonzero (cf.~the length of a family in
\cite[\S4.1, Definition~4]{ZuoNegativity}). In particular,
$0\leq\ell_f\leq n$ and $0\leq v_f\leq b$.
Set
\[
 \lambda_f:=\frac{\ell_f v_f}{b(v_f+1)}
 \leq\frac{n}{b+1}.
\]

\begin{theorem}\label{thm:intro-apps}
Let $f:X\to S$ be a surjective projective morphism with connected
fibers between smooth projective varieties, of relative dimension
$n\geq1$. Let $D\subset S$
be a reduced simple normal crossing divisor. Assume that $f$ is smooth
over $S\setminus D$ and semistable in codimension one
(Definition~\ref{def:semistable-codim-one}).
If $H$ is nef, then for every integer $\nu\geq1$ and every nonzero
coherent subsheaf
$
 W\subset f_*\omega_{X/S}^{\otimes\nu},
$
one has
\begin{equation}\label{eq:viehweg-zuo-higher}
 \mu_H(W)\leq\nu\lambda_f H^b
 \leq\frac{\nu n}{b+1}H^b.
\end{equation}
\end{theorem}

For a curve base, it
recovers Viehweg--Zuo's Arakelov type inequality
\cite{ViehwegZuoNumerical,MoellerViehwegZuoSpecial}.

For families semistable in codimension one, we also derive
canonical class inequality and volume inequality.

\begin{theorem}\label{thm:intro-canonical}
Assume the hypotheses and notation of Theorem~\ref{thm:intro-apps}.
Suppose further that $H$ is big and that the geometric generic fiber
$F$ of $f$ is of general type and admits a good minimal model.

Let $g:X_{\rm can}\to S$ be the relative canonical model. Then
\begin{equation}\label{eq:intro-canonical}
 K_{X_{\rm can}/S}^{n+1}\cdot g^*H^{b-1}
 \leq
 \frac{n(n+1)}{b+1}\,\vol(K_F)H^b.
\end{equation}

If, in addition, $K_{X_{\rm can}/S}$ is nef on $X_{\rm can}$, then
\begin{equation}\label{eq:intro-volume}
 \vol(K_{X/S})
 \leq
 \left(\frac{n(n+1)}{b+1}\right)^b
 \vol(K_F)H^b.
\end{equation}

In particular, if $K_{X/S}$ is $f$-nef and $f$-big, then
\begin{equation}\label{eq:intro-canonical-nef}
 K_{X/S}^{n+1}\cdot f^*H^{b-1}
 \leq
 \frac{n(n+1)}{b+1}\,K_F^n H^b.
\end{equation}
If $K_{X/S}$ is moreover nef on $X$, then
\begin{equation}\label{eq:intro-volume-nef}
 \vol(K_{X/S})
 \leq
 \left(\frac{n(n+1)}{b+1}\right)^b
 K_F^n H^b.
\end{equation}
In all four inequalities, the coefficient $n(n+1)/(b+1)$ may be
replaced by $(n+1)\lambda_f$.
\end{theorem}


For $b=1$, the coefficient in \eqref{eq:intro-canonical} is
$n(n+1)/2$,  which recovers the coefficient in \cite[Theorem 1.1]{LTZ}. 

We next describe equality in the geometric inequality. Using the
classical Viehweg--Zuo cyclic-cover construction
\cite{ViehwegZuoBaseSpaces,LuYangZuoStrict}, we verify that, for a family semistable in codimension one,
the inclusion of the rank-one sheaf into the lower
canonical Hodge extension extends in codimension one
without twisting by the boundary;
see Lemma~\ref{lem:lossless-root}.
This allows us to apply Theorem~\ref{thm:intro-equality} directly to
subsheaves of pluricanonical direct images.

\begin{theorem}\label{thm:geometric-equality}
Assume the hypotheses of Theorem~\ref{thm:intro-apps}, with $b\geq2$
and $H$ ample. If, for some $\nu\geq1$ and some nonzero coherent
subsheaf $W\subset f_*\omega_{X/S}^{\otimes\nu}$,
\begin{equation}\label{eq:geometric-equality}
 \mu_H(W)=\frac{n\nu}{b+1}H^b,
\end{equation}
then $v_f=b$, $\ell_f=n$, $D=\varnothing$ and
$S\simeq\bbB^b/\Gamma$ is a compact ball quotient. Moreover,
\[
 c_1(W)\equiv\frac{\rk W\,n\nu}{b+1}K_S.
\]
\end{theorem}

\subsection{Relation to previous work}

Arakelov inequalities originate in
Arakelov's work on the geometric Shafarevich conjecture for families of
curves over a smooth curve \cite{Arakelov}, see also \cite{Tan95, ViehwegZuoNumerical}. Faltings proved an analogous inequality
for families of abelian varieties over a curve \cite{FaltingsAbelian}. Later, Viehweg--Zuo made foundational contributions to the higher dimensional theory of Arakelov inequalities. For weight-one variations of Hodge structure arising from families of abelian varieties over higher dimensional bases, they established Arakelov-type inequalities and characterized equality in terms of locally symmetric and Shimura-type geometry under suitable additional assumptions \cite{ViehwegZuo}. They also studied numerical bounds and strictness for semistable families of curves and certain higher-dimensional manifolds over curves \cite{ViehwegZuoNumerical}. Building on these developments, M\"oller--Viehweg--Zuo obtained bounds for pluricanonical direct images \cite{MoellerViehwegZuoSpecial} and established numerical characterizations of Shimura varieties involving Arakelov equality and Higgs theoretic conditions \cite{MoellerViehwegZuo}. In \cite[Theorem~1.1]{BrotbekBrunebarbe}, Brotbek--Brunebarbe
established Arakelov--Nevanlinna inequalities for polarized variations
of Hodge structure on log-smooth projective pairs.
Their results control the Nevanlinna characteristic of
the Griffiths line bundle and yield applications to
hyperbolicity. More recently,
Costantini--Greb--Tamborini proved Arakelov inequalities for variations
arising from principally polarized abelian varieties and studied equality
for ball quotients in $\mathcal A_g$ \cite{CostantiniGrebTamborini}.
The relation between their slope and length equalities and our rank-one
Arakelov equality is described in Section~\ref{sec:weight-one}.
Hu--L\"u--Zuo \cite{HuLuZuo} prove strictness in rank at least two
for subsheaves of pluricanonical direct images over curves and relate
equality in the canonical class inequality to Kobayashi geodesics.

Arakelov inequalities also arise in boundedness problems.
For canonically polarized families, Bedulev--Viehweg
and Kov\'acs--Lieblich established boundedness results
over curves and higher-dimensional bases, respectively
\cite{BedulevViehweg,KovacsLieblich}.
Ascher--Taji treated families with semiample canonical bundle \cite{AscherTaji}; see also
orbifold generic semipositivity \cite{CampanaPaun}.

For higher-dimensional bases, Lu--Tan--Zuo proved canonical class and
volume inequalities for fibred spaces by a  pluricanonical limit of Arakelov type inequalities \cite{LTZ}.
Kov\'acs--Taji gave a Hodge-theoretic formulation for canonically polarized families \cite{KovacsTaji}. Shentu proved
explicit Arakelov inequalities for families of stable minimal models and
pairs, and derived canonical-class inequalities by a pluricanonical
limit \cite{ShentuGSB,ShentuPairs}.

The geometric applications below use the classical comparison between
the deformation Higgs sheaf and the Hodge bundle of a cyclic cover
\cite[\S4]{ViehwegZuoBaseSpaces}; see also
\cite[Proposition~2.4]{LuYangZuoStrict} for the construction with a
possibly singular branch divisor. We use the comparison to retain the
Kodaira--Spencer rank and length in the Arakelov bound. In the
semistable setting, the pluricanonical integral estimate of Takayama
\cite[\S4]{TakayamaNS} also allows us to work with the untwisted
rank-one input in the lower canonical extension.

The equality arguments combine the parabolic harmonic-bundle
correspondence and Mochizuki's residue and weight-filtration theorems
\cite{Mochizuki,MochizukiNilpotent} with the symmetric-power
structure forced by the sharp Arakelov equality. The resulting
Miyaoka--Yau identities and boundary properties lead to the
uniformization theorems of Deng and Cadorel \cite{DengBall,Cadorel}.


\paragraph{{\bf Organization.}}
Section~\ref{sec:preliminary} recalls the Hodge-theoretic setup.
Section~\ref{sec:arakelov} proves the Arakelov inequalities.
Section~\ref{sec:equality} treats equality for ample $H$ and its
application to weight-one variations, and
Section~\ref{sec:canonical-model-equality} treats the nef-and-big
case. Section~\ref{sec:applications} treats pluricanonical direct
images, the equality case and the metric on the highest Hodge line.
Section~\ref{sec:canonical} gives the canonical class and volume
inequalities.

\vspace{0.1cm}
\noindent{\bf Acknowledgements}
The author thanks Prof. Kang Zuo and Sheng-Li Tan for suggesting the study
of Arakelov inequalities over higher-dimensional bases and for their help and encouragement over the years. The author also thanks Prof. Junchao Shentu  for useful discussions. 
An earlier version of this paper was communicated to
Junchao Shentu on October 6, 2026, and to Kang Zuo on
November 19, 2026. The author subsequently became aware
of the closely related and independent work of
Claudio Pfammatter \cite{Pfammatter}.

The author was supported by the NSF of China, and
the Natural Science Foundation of Shanghai (Pioneering Research Program: Grant No.~26YL1400400).

\vspace{0.1cm}
\noindent\textbf{AI declaration.}
The author formulated the research questions and mathematical strategy.
ChatGPT (5.6 sol, Astra 6.2) was used to explore proof strategies for some results (particularly for Lemma 4.6-4.8 in Section~4 ) and to assist with English revision. The author takes full
responsibility for the mathematical arguments, references, and contents
of the paper.


\section{Preliminary material}\label{sec:preliminary}

\subsection{Notation and conventions}

All varieties are defined over $\mathbb C$. A \emph{log-smooth pair}
$(Y,B)$ consists of a smooth variety $Y$ and a reduced simple normal
crossing divisor $B$. We write $\Omega_Y^1(\log B)$ for its
logarithmic cotangent bundle and
$T_Y(-\log B):=\Omega_Y^1(\log B)^\vee$ for its logarithmic
tangent bundle.

For a morphism $f:X\to S$ between smooth varieties, put
$K_{X/S}:=K_X-f^*K_S$ and
$\omega_{X/S}:=\omega_X\otimes f^*\omega_S^{-1}$.
For a torsion-free coherent sheaf $\cE$, denote its reflexive hull
by $\cE^{\vee\vee}$. 

If $\cE$ has positive rank $r$, its determinant is
\[
 \det\cE:=(\bigwedge^r\cE)^{\vee\vee},
 \qquad c_1(\cE):=c_1(\det\cE).
\]
For a nef divisor $H$, we write
$\deg_H(\cE):=c_1(\cE)H^{b-1}$.
A big open subset is a Zariski open subset whose
complement has codimension at least two.

Let
$\overline{\operatorname{Mov}}_1(S)$ denote the closed cone of
movable numerical curve classes (the closure of the cone generated by
classes of curves moving in families covering $S$). For
$\alpha\in\overline{\operatorname{Mov}}_1(S)$, set
\[
 \mu_\alpha(\cE):=\frac{c_1(\cE)\cdot\alpha}{\rk\cE}.
\]
Thus $\mu_H=\mu_{H^{b-1}}$ for a nef divisor $H$ on a smooth
projective variety of dimension $b$. The volume $\vol(A)$ of a
divisor $A$ is computed on its ambient variety; in particular,
$\vol(K_{X/S})$ is taken on $X$.

\subsection{Variations of Hodge structure and associated Higgs bundles}

Let $U$ be smooth, and let $\mathbb W$ be a polarized pure complex
variation of Hodge structure on $U$. Its underlying complex local
system defines a holomorphic flat bundle
\[
 \mathscr E_{\mathbb W}:=\mathbb W\otimes_{\mathbb C}\cO_U,
\]
with natural flat connection $\nabla_{\mathbb W}$ and a decreasing
holomorphic Hodge filtration
$F^\bullet\mathscr E_{\mathbb W}$. Griffiths transversality is
\[
 \nabla_{\mathbb W}(F^p\mathscr E_{\mathbb W})
 \subseteq F^{p-1}\mathscr E_{\mathbb W}\otimes\Omega_U^1.
\]
Here $\Gr_F^p\mathscr E_{\mathbb W}$ means
$F^p\mathscr E_{\mathbb W}/F^{p+1}\mathscr E_{\mathbb W}$.

Taking the associated graded of the filtration yields the Higgs
bundle
\[
 \mathscr H=\bigoplus_p\mathscr H^p,\qquad
 \mathscr H^p:=\Gr_F^p\mathscr E_{\mathbb W},\qquad
 \theta:\mathscr H^p\longrightarrow
 \mathscr H^{p-1}\otimes\Omega_U^1.
\]
The maps are induced by the flat connection, and
$\theta\wedge\theta=0$. A \emph{graded logarithmic Higgs bundle}
on a log-smooth pair $(Y,B)$ similarly consists of a graded bundle
$\bigoplus_p\cE^p$ and an integrable map
\[
 \theta:\cE^p\longrightarrow
 \cE^{p-1}\otimes\Omega_Y^1(\log B).
\]
Here the superscript $p$ is a Hodge-filtration index, not a weight
index; a uniform shift of these indices does not change the Higgs
structure.

For an admissible graded-polarizable variation of \emph{mixed}
Hodge structure $\cV$, the increasing weight filtration $W_\bullet$
is by sub-local systems. We put
$\Gr_k^W\cV:=W_k\cV/W_{k-1}\cV$; each such graded term is a
polarized pure variation of Hodge structure of weight $k$. We use
$\Gr_k^W$ also for the induced weight-graded terms of the associated
Higgs bundle. The canonical filtered extensions in the admissible
setting are as in \cite{ShentuGSB,DengNilpotent}; the Hodge and
weight filtrations play different roles throughout.

\subsection{Local monodromy, canonical extensions, and parabolic Higgs bundles}

Let $(Y,B)$ be log smooth and let $\mathbb W$ be a polarized pure
complex variation on $Y\setminus B$ with its tame canonical
extension. At a general point of a component $B_i\subset B$, choose
a transverse punctured disk $\Delta^*$; its positive meridian
has local monodromy $T_i$. We call the monodromy \emph{unipotent}
when $T_i$ is unipotent, and \emph{trivial} when $T_i=I$.
Unipotence alone does not imply triviality.

The flat bundle of $\mathbb W$ has a Deligne logarithmic extension
with a logarithmic connection along $B$; in the unipotent case the
residue of the connection is nilpotent. The corresponding filtered
Hodge extension gives a canonical parabolic Higgs bundle
\[
 (\cH_*,\theta),\qquad
 \cH_0\ \text{its index-zero term},\qquad
 \theta:\cH_0^p\longrightarrow
 \cH_0^{p-1}\otimes\Omega_Y^1(\log B).
\]
The star records the entire real-indexed parabolic filtration,
whereas the subscript $0$ selects the index-zero lattice; it does
not mean the degree-zero Hodge piece. In the admissible setting
below, we use the lower canonical extension and its zero-index
Higgs term as in \cite[\S2.2, Definition~2.6 and Theorem~2.8]{ShentuGSB}; see also
\cite{Mochizuki,DengNilpotent}.

We fix the parabolic-index convention used in the degree arguments.
On a smooth projective curve $C$ meeting $B$ transversally, write
$a\in(-1,0]$ for a parabolic jump and $\beta:=-a\in[0,1)$
for its nonnegative weight. If $\cG_*$ is a parabolic bundle on
$C$, $\cG_0$ denotes its index-zero term and
$\Gr_a^P(\cG_*)$ its graded quotient at $P\in C\cap B$.
Our parabolic degree is
\begin{equation}\label{eq:prelim-parabolic-degree}
\begin{aligned}
 \operatorname{par}\!\deg(\cG_*)
 &=\deg\cG_0
   -\sum_{P\in C\cap B}\sum_{a\in(-1,0]}
     a\,\rk\Gr_a^P(\cG_*)\\
 &=\deg\cG_0
   +\sum_{P\in C\cap B}\sum_{\beta\in[0,1)}
     \beta\,\rk\Gr_{-\beta}^P(\cG_*).
\end{aligned}
\end{equation}

For a parabolic bundle $\cG_*$ on a log-smooth pair of any
dimension, $\operatorname{par}\ch_i(\cG_*)$ denotes the $i$-th component
of the parabolic Chern character. If all its parabolic weights vanish, then
$\operatorname{par}\ch_i(\cG_*)=\ch_i(\cG_0)$.

For a polarized complex variation, the zero-index lattice is the
associated graded of the Deligne extension with residue eigenvalues
in $[0,1)$; its parabolic prolongations are identified with the
prolongations defined by the Hodge metric by
\cite[Theorem~A]{DengNilpotent}. Thus the weights $\beta$ above are
the residue eigenvalues in $[0,1)$, and the monodromy eigenvalues
are $\exp(-2\pi i\beta)$. In particular, zero parabolic weights
correspond to unipotent local monodromies, but do not force $T_i=I$.
The residue of the logarithmic \emph{Higgs field} is distinct
from the residue of the logarithmic flat connection. In particular,
vanishing of the Higgs residue is an additional hypothesis in
Lemma~\ref{lem:boundary-zero-residue}, not a consequence of
zero weights. This distinction will be used when removing the
auxiliary boundary in Section~\ref{sec:equality}.

\subsection{Geometric origin of the Hodge-theoretic input}

The geometric Hodge-theoretic input is based on the classical
Viehweg--Zuo cyclic-cover construction \cite{ViehwegZuoBaseSpaces}.
For simple normal crossing pairs we use Shentu's mixed-Hodge-theoretic
formulation \cite{ShentuGSB,ShentuStratified}. We recall its geometric
setting.
Let $S$ be a smooth projective complex variety of dimension
$b\geq1$, and let $D\subset S$ be a reduced simple normal crossing
divisor. Put $H:=K_S+D$ and $U:=S\setminus D$.
Let $f:(X,\Delta)\to S$ be projective of relative dimension
$n:=\dim X-\dim S$, where $X$ is a simple normal crossing scheme
and $\Delta$ is an effective $\mathbb Q$-divisor
with coefficients in $[0,1]$ such that $(X,\Delta)$
is a simple normal crossing pair. Set $X^\circ:=f^{-1}(U)$.
Assume that $(X^\circ,\Delta|_{X^\circ})\to U$ is a simple
normal crossing family: locally it embeds in a smooth $U$-scheme,
with $X^\circ$ defined by $z_1\cdots z_r=0$ and
$\Delta|_{X^\circ}=\sum_j a_j(y_j=0)|_{X^\circ}$, as in
\cite[Definition~2.11]{ShentuGSB}. Assume also that
$\operatorname{Supp}\Delta$ contains no irreducible component of
$f^{-1}(D)$.

The additional input is a torsion-free rank-one sheaf $\mathscr M$
on $S$ admitting a nonzero morphism
\[
 \mathscr M^{\otimes k}\longrightarrow
 f_*\mathcal O_X(kK_{X/S}+k\Delta)
\]
for some $k\geq1$ with $k\Delta$ integral.

Under these hypotheses, Shentu \cite[Theorem~2.12]{ShentuGSB}
constructs a closed algebraic subset $E\supseteq D$,
a closed algebraic subset $Z\subset S$ of codimension
at least two, and an admissible graded-polarizable
real variation of mixed Hodge structure $\cV$
on $S\setminus E$.
Both $D\setminus Z$ and $E\setminus Z$ are
reduced simple normal crossing divisors on $S\setminus Z$.
Let $(\mathscr V,F^\bullet)$ denote its Hodge-filtered holomorphic
bundle, and define the highest Hodge-filtration index by
\[
 w:=\max\{p\mid F^p\mathscr V\neq0\}.
\]
The lower canonical logarithmic Higgs bundle on
$(S\setminus Z,\,E\setminus Z)$ is denoted
$(\widetilde{\mathcal H},\theta)$; here
$\widetilde{\mathcal H}^{p}$ is its Hodge-graded term of index
$p$. The construction gives an injection
\[
 \mathscr M(-D)|_{S\setminus Z}
 \hookrightarrow\widetilde{\mathcal H}^{w}.
\]

The Higgs field on the subsheaf generated by this
image takes values in the tensor product with
$\Omega^1_{S\setminus Z}(\log(D\setminus Z))$,
whereas the ambient Higgs field is logarithmic
along $E\setminus Z$.

\subsection{Generated Higgs subsystems and Hodge length}
\label{sec:hodge-setup}

From now on, we work in the setting of
\cite[Assumption~2.9]{ShentuGSB}.
Let $L$ be a torsion-free coherent sheaf of rank one
on $S$ admitting an injection
\[
 L|_{S\setminus Z}\hookrightarrow
 \widetilde{\mathcal H}^{w}
\]
such that the Higgs subsheaf generated by its image
has Higgs field logarithmic along $D\setminus Z$.
In the geometric setting above, $L=\mathscr M(-D)$.
Put $\overline L:=L^{\vee\vee}$.

In particular, the setup includes a rank-one subsheaf of the highest
Hodge bundle of a polarized pure complex variation on $S\setminus D$
with unipotent local monodromies along $D$: in this case one takes
$E=D$ and $Z=\varnothing$. A complex variation may also be viewed in
the graded-polarizable real setting by adjoining its conjugate when
the Hodge indices of the conjugate lie in the same range, as for the
weight-one variations and their exterior powers considered below.

In the abstract setting, $(\mathscr V,F^\bullet)$ again denotes
the filtered holomorphic bundle of $\cV$. The \emph{Hodge length} of $\cV$ is
\begin{equation}\label{eq:prelim-hodge-length}
 \ell(\cV):=\min\{j\geq0\mid
 F^{w-j}\mathscr V=\mathscr V\},
\end{equation}
where $w$ is the highest Hodge-filtration index.
In the geometric setting of the preceding subsection,
$\ell(\cV)\leq n$ by \cite[Theorem~2.12]{ShentuGSB}.

Let $W_\bullet$ denote the weight filtration induced on
$\widetilde{\mathcal H}$. Write
\[
 W_k(\widetilde{\mathcal H}^{w})
 :=W_k\widetilde{\mathcal H}\cap\widetilde{\mathcal H}^{w}.
\]
Let $w_0$ be the smallest integer such that the image of $L$
is contained in $W_{w_0}(\widetilde{\mathcal H}^{w})$.
By the minimality of $w_0$, the induced morphism
\[
 L|_{S\setminus Z}\longrightarrow
 \Gr^W_{w_0}(\widetilde{\mathcal H}^{w})
\]
is nonzero, hence injective.
The variation $\Gr^W_{w_0}\cV$ is pure of weight $w_0$,
with canonical logarithmic Higgs bundle
$\Gr^W_{w_0}\widetilde{\mathcal H}$. Thus $w_0$ is a
\emph{weight} index, whereas $w$ and $w-p$ below are
\emph{Hodge} indices.

Following \cite[Theorem~2.10, Step~2]{ShentuGSB}, let
\[
 \cL=\bigoplus_{p=0}^{m}L^p,\qquad L^0=L,
\]
be the graded Higgs subsystem generated by $L$ inside
$\Gr^W_{w_0}\widetilde{\mathcal H}$, where $m$ is maximal with
$L^m\neq0$. Set $L^p=0$ for $p>m$. The superscript $p$
on $L^p$ counts the number of Higgs iterations: $L^p$ lies
in Hodge degree $w-p$ of
$\Gr^W_{w_0}\widetilde{\mathcal H}$; it is neither a
Hodge-filtration index nor a weight index.
The restricted Higgs maps are
\[
 \theta_p:=\theta|_{L^p}:
 L^p\longrightarrow L^{p+1}\otimes
 \Omega_{S\setminus Z}^1\bigl(\log(D\setminus Z)\bigr).
\]
Their iterates are denoted
\[
 \theta^{(p)}:
 L\otimes\Sym^pT_{S\setminus Z}
 \bigl(-\log(D\setminus Z)\bigr)
 \longrightarrow L^p,\qquad
 \theta^{(0)}=\operatorname{id}_L.
\]
Finally, set
\[
 r_p:=\rk L^p,\qquad
 R:=\sum_{p=0}^{m}r_p=\rk\cL,\qquad
 e:=r_1.
\]
The construction gives $m\leq\ell(\cV)$; the symmetric
factorization of the iterated Higgs action will be used in
Lemma~\ref{lem:symmetric}. We write $(L^p)^{\vee\vee}$ for the reflexive
extension to $S$ and use these extensions to compute the first Chern
classes of $L^p$ and $\cL$.


\section{The sharp Arakelov inequality}\label{sec:arakelov}

\subsection{Degree estimates}

In this section, we use the Hodge-theoretic setup of
Section~\ref{sec:hodge-setup} and the parabolic conventions
fixed in Section~\ref{sec:preliminary}, especially
\eqref{eq:prelim-parabolic-degree}.

\begin{lemma}
\label{lem:CI-hodge-negativity}
In the Hodge-theoretic setup above, the line bundle
$(\det\cL)^\vee$ is pseudo-effective, where the determinant is taken
on $S$ after reflexive extension. In particular, for every
$\alpha\in\overline{\operatorname{Mov}}_1(S)$,
\begin{equation}\label{eq:CI-Hodge-nonpositive}
 c_1(\cL)\cdot\alpha\leq0.
\end{equation}
\end{lemma}

\begin{proof}
Put $V=S\setminus Z$, $U'=V\setminus E$, and let $(\cH_*,\theta)$
be the canonical parabolic Higgs bundle of $\Gr^W_{w_0}\cV$ on
$(V,E|_V)$. Write $R=\rk\cL$ and $M=\det\cL$, taking the
reflexive determinant on $S$. Taking exterior powers on the locally
free locus and extending by reflexivity yields a nonzero morphism
\[
 M|_V\longrightarrow\bigwedge^R\cH_0.
\]
Its image lies in the kernel of the induced Higgs field: at the
generic point, the Higgs action on the determinant is the trace of
the action on $\cL$, and each contraction of the latter lowers the
Hodge index and hence has trace zero.

Equip $\bigwedge^R\cH|_{U'}$ with the induced Hodge metric $h$,
and denote its Higgs field by $\Theta$. The Hodge curvature formula
(\cite[\S2.4, (2.1)]{BrunebarbeSymmetric}; equivalently, the
harmonic-bundle curvature identity) gives, for a section $u$ in
$\ker\Theta$ and a tangent vector $v$ of type $(1,0)$,
\[
 \langle R_h(v,\bar v)u,u\rangle_h
 =-\|\Theta_v^*u\|_h^2\leq0.
\]
This identity applies to complex polarized variations and their
exterior powers by the harmonic-bundle equations. For a local
holomorphic frame $s$ of $M$, its image $u$ is a holomorphic section
of the exterior-power bundle on $U'$. The curvature inequality and
the Cauchy--Schwarz inequality in the formula for
$\partial\bar\partial\log\|u\|_h^2$ show that
$\varphi=\log\|u\|_h^2$ is plurisubharmonic on the nonvanishing locus.
It extends as a plurisubharmonic function across the zero locus,
since the norm of $u$ is locally bounded above on $U'$.

By \cite[Theorem~A and \S1.6]{DengNilpotent}, sections of $\cH_0$
have sub-polynomial Hodge norm growth at the boundary. In particular,
near a smooth point of $E|_V$ with local coordinates $(t,z')$ in
which $E=(t=0)$, the exterior-power norm of $u$ satisfies
$\|u\|_h\leq C_\varepsilon|t|^{-\varepsilon}$ for every
$\varepsilon>0$, locally uniformly in $z'$. Thus, for each
$\delta>0$, the subharmonic function
$\varphi(t,z')+\delta\log|t|$ on a punctured transverse disk is
bounded above near $t=0$ (take $2\varepsilon<\delta$).
On a smaller polydisk with transverse radius $r$, the maximum
principle gives
\[
 \varphi(t,z')+\delta\log(|t|/r)
 \leq\sup_{|\tau|=r}\varphi(\tau,z').
\]
The right-hand side is bounded above uniformly for $z'$ in a
relatively compact polydisk. Letting $\delta\downarrow0$ shows that
$\varphi$ is locally bounded above across the smooth boundary, so it
extends plurisubharmonically there. The remaining boundary strata
and $Z$ have codimension at least two; the Hartogs extension theorem
for plurisubharmonic functions extends these local weights across
them. The extensions obey the original transition laws and are the
weights of a singular Hermitian metric on $M^\vee$ with semipositive
curvature current. Consequently $M^\vee$ is pseudo-effective,
and it has nonnegative degree on every movable curve class.
\end{proof}

\begin{proposition}
\label{prop:Shentu-proof}
Assume $H$ is nef and big in the Hodge-theoretic setup above.
The iterated Higgs maps extend to generically surjective morphisms
\[
 \overline L\otimes T_S(-\log D)^{\otimes p}
 \longrightarrow (L^p)^{\vee\vee}
 \qquad (0\le p\le m),
\]
and the generated subsystem satisfies
\begin{equation}\label{eq:c1L-nonpositive}
 c_1(\cL)H^{b-1}\leq0,
\end{equation}
together with
$
 m\leq \ell(\cV),
$
where $\ell(\cV)$ is the Hodge length.

Then
\begin{equation}\label{eq:Shentu-slope}
 \mu_H(L)-\mu_H(L^p)
 \leq
 p\,\mu_H(\Omega_S^1(\log D))
 \qquad (0\le p\le m),
\end{equation}
and hence
\begin{equation}\label{eq:Shentu-summed}
 c_1(L)H^{b-1}
 \leq
 \frac1b\frac{\sum_{p=0}^{m}p\,r_p}{R}H^b
 +
 \frac{c_1(\cL)H^{b-1}}{R}.
\end{equation}
\end{proposition}

\begin{proof}
The iterated maps and the Hodge-length bound follow from the
construction in \cite[Theorem~2.10, Step~2]{ShentuGSB}.
Since $H$ is nef, $H^{b-1}$ is a movable class, so
Lemma~\ref{lem:CI-hodge-negativity} gives \eqref{eq:c1L-nonpositive}.

We use Shentu's slope estimate \cite[proof of Theorem~2.10,
ample case]{ShentuGSB}, retaining the individual degree inequalities
and the total degree of the generated subsystem for the equality
analysis. In the present nef and big setting, the logarithmic
cotangent bundle $\Omega:=\Omega_S^1(\log D)$ is $\mu_H$-semistable
by \cite[Theorem~C]{GuenanciaTaji} (the pair is log smooth, minimal,
and of log general type), and its tensor powers are semistable by
\cite[Theorem~4.2 and Proposition~4.4]{GKPMovable} for the movable
class $H^{b-1}$.

Taking reflexive extensions does not change ranks or first Chern
classes. Dualizing the iterated maps gives, in codimension one,
\[
 (\overline L\otimes (L^p)^\vee)^{\vee\vee}
 \hookrightarrow \Omega^{\otimes p}.
\]
If $F_p$ is the saturation of the image, its $H$-degree cannot decrease,
since $H$ is nef. Consequently
\[
 \mu_H(L)-\mu_H(L^p)
 \leq \mu_H(F_p)
 \leq \mu_H(\Omega^{\otimes p})
 =p\,\mu_H(\Omega).
\]
This is \eqref{eq:Shentu-slope}. Using $c_1(\Omega)=H$ and
$\rk\Omega=b$, multiply by $r_p$ and sum over $0\leq p\leq m$ to get
\[
 c_1(\cL)H^{b-1}
 \geq R c_1(L)H^{b-1}-\frac{1}{b}\sum_{p=0}^m p r_p H^b.
\]
Rearranging proves \eqref{eq:Shentu-summed}. Its last term is
nonpositive by \eqref{eq:c1L-nonpositive}.
\end{proof}

\subsection{Graded Higgs algebras}

\begin{lemma}\label{lem:symmetric}
At the generic point $\eta$ of $S$, the iterated Higgs action factors
through the symmetric power:
\[
 \theta^{(p)}_\eta:
 L_\eta\otimes\Sym^pT_{S,\eta}(-\log D)
 \twoheadrightarrow L^p_\eta.
\]
After choosing a generator of $L_\eta$, the graded vector space
\[
 A_L:=\bigoplus_{p=0}^{m}L^p_\eta
\]
is therefore a finite-dimensional standard graded algebra
\[
 A_L\simeq \Sym_K(V_{\rm eff})/I,
 \qquad K=\mathbb C(S),
\]
with
\[
 \dim_KV_{\rm eff}=e\leq b.
\]
\end{lemma}

\begin{proof}
Put $K=\mathbb C(S)$, $V=T_{S,\eta}(-\log D)$, and choose a
nonzero generator $\ell$ of $L_\eta$. Integrability
$\theta\wedge\theta=0$ says that the contractions by elements of
$V$ commute. By the universal property of the symmetric algebra,
they define a graded $\Sym_K(V)$-action on $A_L$. By construction
$A_L$ is the cyclic module generated by $\ell$; hence the map
$P\mapsto P\cdot\ell$ identifies it with $\Sym_K(V)/J$, where $J$
is the homogeneous annihilator ideal of $\ell$. In particular this
identification gives the asserted symmetric factorization in each
degree. Writing $J_1=J\cap V$, the quotient factors through
$\Sym_K(V/J_1)$, with homogeneous kernel $I$. Its degree-one part
is $L^1_\eta$, so $V_{\rm eff}:=V/J_1$ has dimension $e\leq b$.
\end{proof}

\subsection{Hilbert functions}

\begin{lemma}
\label{lem:mean-degree}
Let
$
 A=\bigoplus_{p=0}^{m}A_p
$
be a finite-dimensional standard graded algebra over a field, with
\[
 h_0=1,\qquad h_1=e>0,\qquad h_p=\dim A_p,
\]
and $A_m\neq0$, $A_{m+1}=0$. Then
\begin{equation}\label{eq:mean-degree}
 \frac{\sum\limits_{p=0}^{m}p\,h_p}{\sum\limits_{p=0}^{m}h_p}
 \leq\frac{em}{e+1}.
\end{equation}
Equality holds if and only if
\[
 h_p=\binom{e+p-1}{p}
 \qquad(0\leq p\leq m),
\]
equivalently
\[
 A\simeq
 K[x_1,\dots,x_e]/(x_1,\dots,x_e)^{m+1}.
\]
\end{lemma}

\begin{proof}
Choose a homogeneous presentation
\[
 A\simeq K[x_1,\dots,x_e]/J_0.
\]

Replacing $J_0$ by the monomial initial ideal
$J:=\operatorname{in}(J_0)$ preserves the Hilbert function
\cite[Chapter~15]{Eisenbud}. Let $\mathfrak S_p$ be the standard
monomials of degree $p$ for $J$. Then $h_p=|\mathfrak S_p|$, and every
divisor of a standard monomial is standard.

We first prove
\begin{equation}\label{eq:hilbert-step}
 (p+1)h_{p+1}\leq(p+e)h_p.
\end{equation}

Indeed, let
\[
 u=x_1^{a_1}\cdots x_e^{a_e}\in\mathfrak S_{p+1}.
\]
For $a_i>0$, the predecessor $u/x_i$ belongs to $\mathfrak S_p$.

Give the edge $u/x_i\to u$ weight $a_i$. Its total incoming weight is
\[
 \sum_{i=1}^e a_i=p+1.
\]

Conversely, if
\[
 v=x_1^{b_1}\cdots x_e^{b_e}\in\mathfrak S_p,
\]
any standard successor is $x_iv$, with edge weight $b_i+1$.

Thus the total outgoing weight from $v$ is at most
\[
 \sum_{i=1}^e(b_i+1)=p+e.
\]
Counting these weighted edges at both ends proves
\eqref{eq:hilbert-step}.

Set
\[
 N_p:=\binom{e+p-1}{p},
\]
the dimension of the degree-$p$ piece of $K[x_1,\dots,x_e]$. Since
\[
 (p+1)N_{p+1}=(p+e)N_p,
\]
\eqref{eq:hilbert-step} implies that
\[
 a_p:=\frac{h_p}{N_p}
\]
is nonincreasing. To compare the weighted means, note that
\begin{align*}
 &\Bigl(\sum_{p=0}^m p\,a_pN_p\Bigr)
  \Bigl(\sum_{q=0}^m N_q\Bigr)
 -\Bigl(\sum_{p=0}^m pN_p\Bigr)
  \Bigl(\sum_{q=0}^m a_qN_q\Bigr)\\
 &\qquad=
 \sum_{0\leq p<q\leq m}(p-q)N_pN_q(a_p-a_q)\leq0.
\end{align*}
Therefore
\[
 \frac{\sum\limits_{p=0}^m p\,h_p}{\sum\limits_{p=0}^m h_p}
 \leq
 \frac{\sum\limits_{p=0}^m p\,N_p}{\sum\limits_{p=0}^m N_p}.
\]
The standard binomial identities
\[
 \sum\limits_{p=0}^mN_p=\binom{e+m}{m},
 \qquad
 \sum\limits_{p=0}^m pN_p
 =e\binom{e+m}{m-1}
\]
give
\[
 \frac{\sum\limits_{p=0}^m p\,N_p}{\sum\limits_{p=0}^m N_p}
 =\frac{em}{e+1},
\]
which proves \eqref{eq:mean-degree}.

Suppose equality holds. Each term in the double sum is nonpositive
and $N_pN_q>0$. Thus $a_p=a_q$ for $p<q$. Since $a_0=1$,
we have $a_p=1$ for $0\leq p\leq m$, or
\[
 h_p=N_p=\binom{e+p-1}{p}.
\]
Conversely, these ranks give equality in \eqref{eq:mean-degree}.
For the original ideal $J_0$, the identities $h_p=N_p$ for
$p\leq m$ imply $(J_0)_p=0$ in those degrees, whereas $A_{m+1}=0$
gives
\[
 (J_0)_{m+1}=K[x_1,\dots,x_e]_{m+1}.
\]
Since $J_0$ is homogeneous, it follows that
\[
 J_0=(x_1,\dots,x_e)^{m+1}.
\]
This proves the assertion about equality.
\end{proof}

\subsection{The Arakelov inequality}

\begin{proof}[Proof of Theorem~\ref{thm:intro-main}]
Suppose first that $H$ is nef but not big. Then $H^b=0$, and
$\alpha:=H^{b-1}$ is movable. The claim is immediate if $\alpha=0$.
Otherwise, Lemma~\ref{lem:CI-hodge-negativity} gives
\begin{equation}\label{eq:nef-nonbig-Hodge}
 c_1(\cL)\cdot\alpha\leq0.
\end{equation}
Set $\Omega:=\Omega_S^1(\log D)$. Since $H$ is pseudo-effective,
Campana--P\u{a}un's generic semipositivity
\cite[Theorem~1.3]{CampanaPaunMovable} gives
$c_1(Q)\cdot\alpha\geq0$ for every torsion-free quotient $Q$
of $\Omega$. But
\[
 \mu_\alpha(\Omega)=\frac{H\cdot\alpha}{b}
 =\frac{H^b}{b}=0.
\]
The quotient criterion makes $\Omega$ $\mu_\alpha$-semistable.
By \cite[Theorem~4.2]{GKPMovable}, its tensor powers are also
semistable. Dualizing and saturating the iterated Higgs maps, as in
Proposition~\ref{prop:Shentu-proof}, gives
\[
 r_p c_1(L)\cdot\alpha-c_1(L^p)\cdot\alpha\leq0.
\]
Summing these inequalities yields
\[
 R\,c_1(L)\cdot\alpha\leq c_1(\cL)\cdot\alpha\leq0.
\]
As $R>0$, this proves
$c_1(L)H^{b-1}\leq0=\frac{N}{b+1}H^b$.

Now assume that $H$ is nef and big.

If $e=0$, then Lemma~\ref{lem:symmetric} shows that
the standard graded algebra $A_L$ has no positive-degree part. Hence
$m=0$ and $\cL=L$, so \eqref{eq:c1L-nonpositive} gives
\[
 c_1(L)H^{b-1}\leq0.
\]
The required inequality follows. Henceforth assume $e>0$.

By Proposition~\ref{prop:Shentu-proof},
\[
 c_1(L)H^{b-1}
 \leq
 \frac1b\frac{\sum p\,r_p}{R}H^b
 +
 \frac{c_1(\cL)H^{b-1}}{R}.
\]
By Lemmas~\ref{lem:symmetric} and \ref{lem:mean-degree},
\[
 \frac{\sum p\,r_p}{R}\leq\frac{em}{e+1}.
\]
Moreover Lemma~\ref{lem:symmetric} gives $e\leq b$, and
Proposition~\ref{prop:Shentu-proof} gives
$c_1(\cL)H^{b-1}\leq0$. Hence
\[
 c_1(L)H^{b-1}
 \leq
 \frac{em}{b(e+1)}H^b.
\]
Since $e\leq b$,
\[
 \frac{e}{b(e+1)}
 \leq
 \frac1{b+1}.
\]
Using also $m\leq N$, we conclude that
\[
 c_1(L)H^{b-1}
 \leq
 \frac{em}{b(e+1)}H^b
 \leq
 \frac{m}{b+1}H^b
 \leq
 \frac{N}{b+1}H^b,
\]
which is \eqref{eq:intro-universal}.
\end{proof}

\begin{corollary}\label{cor:effective-hodge-bound}
If $H$ is nef and big, then
\begin{equation}\label{eq:effective-hodge-bound}
 c_1(L)H^{b-1}\leq\frac{em}{b(e+1)}H^b.
\end{equation}
\end{corollary}

\begin{proof}
This is the estimate in the proof of Theorem~\ref{thm:intro-main}
before replacing $e$ and $m$ by $b$ and $N$, respectively. If $e=0$,
then $m=0$ and Lemma~\ref{lem:CI-hodge-negativity} applies directly.
\end{proof}

\begin{remark}\label{rem:sharpness}
The coefficient in Theorem~\ref{thm:intro-main} is optimal. Let
$S=\mathbb B^b/\Gamma$ be a smooth compact unitary Shimura ball quotient
carrying the standard uniformizing variation. After passing to a finite
\'etale cover, one may choose a complex factor whose highest Hodge piece
is a line bundle $A_{\rm unif}$ with
\[
 A_{\rm unif}^{\otimes(b+1)}\simeq K_S;
\]
see \cite[Section~7]{ViehwegZuo} and
\cite[Proposition~6.17]{MoellerViehwegZuo}. For the $N$-th symmetric
power of the uniformizing variation, the highest Hodge line is
$A_{\rm unif}^{\otimes N}$, and hence
\[
 c_1(A_{\rm unif}^{\otimes N})K_S^{b-1}
 =\frac{N}{b+1}K_S^b.
\]
Thus the Hodge-theoretic bound is attained for every $N$.
\end{remark}

\subsection{Extension to movable classes}\label{sec:movable}

We now extend the slope estimate to movable curve classes. The bound
below is generally weaker than the sharp coefficient in
Theorem~\ref{thm:intro-main}; under semistability of the logarithmic
cotangent bundle, the sharp coefficient is recovered.

\begin{theorem}\label{thm:intro-movable}
Keep the Hodge-theoretic setup above, and assume that $H$ is
pseudo-effective. For every
$\alpha\in\overline{\operatorname{Mov}}_1(S)$ and every integer $N\geq\max\{1,\ell(\cV)\}$,
\begin{equation}\label{eq:intro-movable}
 c_1(L)\cdot\alpha
 \leq
 \frac{1}{N+1}\binom{b+N}{N-1} H\cdot\alpha.
\end{equation}
If $\ell(\cV)=0$, then $c_1(L)\cdot\alpha\leq0$.
\end{theorem}

\begin{proof}
Write $\Omega:=\Omega_S^1(\log D)$. By
Lemma~\ref{lem:CI-hodge-negativity},
\begin{equation}\label{eq:movable-higgs-nonpositive}
 c_1(\cL)\cdot\alpha\leq0.
\end{equation}
If $m=0$, then
$\cL=L$ and the assertion follows. Assume $m\geq1$.

By Lemma~\ref{lem:symmetric}, dualizing the iterated Higgs map and
taking reflexive hulls gives, in codimension one,
\[
 \bigl(\overline L\otimes(L^p)^\vee\bigr)^{\vee\vee}
 \hookrightarrow \Sym^p\Omega.
\]
Let $F_p$ be the saturation of its image and
$Q_p=\Sym^p\Omega/F_p$. The sheaf $Q_p$ is a torsion-free quotient of
$\Omega^{\otimes p}$. Generic semipositivity
\cite[Theorem~1.3]{CampanaPaunMovable} gives
$c_1(Q_p)\cdot\alpha\geq0$. Saturation changes the first Chern class
by an effective divisor, whose intersection with $\alpha$ is nonnegative.
Hence
\[
 \bigl(r_pc_1(L)-c_1(L^p)\bigr)\cdot\alpha
 \leq c_1(\Sym^p\Omega)\cdot\alpha
 =\frac{p}{b}\binom{b+p-1}{p}H\cdot\alpha.
\]
Summing for $1\leq p\leq m$, and using
\eqref{eq:movable-higgs-nonpositive}, we obtain
\[
 Rc_1(L)\cdot\alpha
 \leq \frac1b\sum_{p=1}^{m}p\binom{b+p-1}{p}H\cdot\alpha.
\]
Now $R\geq m+1$, while pseudo-effectivity gives $H\cdot\alpha\geq0$.
The identity
\[
 \sum_{p=1}^{m}p\binom{b+p-1}{p}
 =b\binom{b+m}{m-1}
\]
therefore gives
\[
 c_1(L)\cdot\alpha
 \leq \frac{1}{m+1}\binom{b+m}{m-1}H\cdot\alpha.
\]
Denoting the coefficient by $C_m$, we obtain
$$C_{m+1}/C_m=(b+m+1)(m+1)/(m(m+2))>1.$$
Since $m\leq\ell(\cV)\leq N$, this proves
\eqref{eq:intro-movable}.
\end{proof}

\begin{corollary}\label{cor:movable-semistable}
Under the hypotheses of Theorem~\ref{thm:intro-movable}, suppose that
$\Omega_S^1(\log D)$ is $\mu_\alpha$-semistable. Then
\[
 c_1(L)\cdot\alpha\leq\frac{N}{b+1}H\cdot\alpha.
\]
\end{corollary}

\begin{proof}
By \cite[Theorem~4.2 and Proposition~4.4]{GKPMovable}, the tensor
powers of $\Omega_S^1(\log D)$ are $\mu_\alpha$-semistable.
The semistability of the tensor powers and the dual iterated Higgs maps give
\[
 c_1(L)\cdot\alpha
 \leq\frac{1}{b}\frac{\sum_{p=0}^{m}p\,r_p}{R}
 H\cdot\alpha+\frac{c_1(\cL)\cdot\alpha}{R}.
\]
The last term is nonpositive. Lemmas~\ref{lem:symmetric} and
\ref{lem:mean-degree}, together with $H\cdot\alpha\geq0$, give
\[
 c_1(L)\cdot\alpha
 \leq\frac{em}{b(e+1)}H\cdot\alpha
 \leq\frac{N}{b+1}H\cdot\alpha,
\]
where $e=\rk L^1\leq b$; when $m=0$ the claim follows directly
from \eqref{eq:movable-higgs-nonpositive}.
\end{proof}

\section{Equality and ball uniformization}\label{sec:equality}
This section explains what equality means. We first extract its
numerical consequences and identify the generic Higgs algebra
(Proposition~\ref{prop:equality}). In the ample case, we then show
that the resulting symmetric-power system comes from a polarized
subvariation (Lemma~\ref{lem:global-splitting}). Its Chern classes
give the logarithmic Miyaoka--Yau equality. Uniformization and
projective monodromy follow. The weight-one application is treated
at the end of the section. The nef and big case is treated separately
in Section~\ref{sec:canonical-model-equality}.

Throughout this section, $\cL$ denotes the Higgs subsystem generated
by $L$, while $\cM$ denotes the polarized flat summand obtained from it.

\subsection{Numerical equalities}

\begin{proposition}
\label{prop:equality}
Assume the hypotheses of Theorem~\ref{thm:intro-main}, with $H$
nef and big, and let $N\geq\max\{1,m\}$. Suppose
\begin{equation}\label{eq:equality-assumption}
 c_1(L)\cdot H^{b-1}
 =
 \frac{N}{b+1}H^b.
\end{equation}
Then all inequalities in the proof of \eqref{eq:intro-universal}
are equalities. In particular,
\begin{equation}\label{eq:equality-data}
 m=N,\qquad e=b,\qquad
 r_p=\binom{b+p-1}{p}
 \quad(0\leq p\leq N),
\end{equation}
and
\begin{equation}\label{eq:c1-equality-subsystem}
 c_1(\cL)\cdot H^{b-1}=0.
\end{equation}
Moreover,
\begin{equation}\label{eq:each-slope-equality}
 \mu_H(L)-\mu_H(L^p)
 =
 p\,\mu_H\!\left(\Omega_S^1(\log D)\right),
 \qquad 0\leq p\leq N.
\end{equation}
The natural iterated maps
\[
 \overline{\theta}^{(p)}:\overline L\otimes\Sym^p T_S(-\log D)
 \longrightarrow (L^p)^{\vee\vee}
\]
are isomorphisms at the generic point. Let $B_p$ be the effective
zero divisor of the determinant of $\overline{\theta}^{(p)}$.
Then $B_p\cdot H^{b-1}=0$. If $H$ is ample, the maps
are isomorphisms:
\begin{equation}\label{eq:graded-reflexive}
 (L^p)^{\vee\vee}
 \simeq
 \overline L\otimes
 \Sym^pT_S(-\log D).
\end{equation}
\end{proposition}

\begin{proof}
Since $H^b>0$ and $N\geq1$, the right-hand side of
\eqref{eq:equality-assumption} is positive. If $m=0$, then
$\cL=L$, contradicting \eqref{eq:c1L-nonpositive}. Thus $m\geq1$
and $e>0$. The proof of Theorem~\ref{thm:intro-main} gives
\begin{align*}
 c_1(L)H^{b-1}
 &\leq
 \frac1b\frac{\sum p\,r_p}{R}H^b
 +\frac{c_1(\cL)H^{b-1}}{R}\\
 &\leq
 \frac{em}{b(e+1)}H^b
 \leq
 \frac{m}{b+1}H^b
 \leq
 \frac{N}{b+1}H^b.
\end{align*}
The correction term is nonpositive. Since $N\geq1$ and the endpoints
agree by \eqref{eq:equality-assumption}, all inequalities are
equalities. Thus
\[
 c_1(\cL)H^{b-1}=0,
 \qquad m=N,
 \qquad e=b,
\]
and equality holds in Lemma~\ref{lem:mean-degree}. This proves
\eqref{eq:equality-data} and \eqref{eq:c1-equality-subsystem}.

The individual slope defects
\[
 p\,\mu_H(\Omega_S^1(\log D))
 -
 \left(\mu_H(L)-\mu_H(L^p)\right)
\]
are nonnegative by \eqref{eq:Shentu-slope}. Their rank-weighted sum
is zero, so each defect vanishes. Hence
\eqref{eq:each-slope-equality} holds.

The symmetric iterated maps extend as morphisms between reflexive
sheaves (by \cite[Proposition~1.6]{HartshorneReflexive}). By
\eqref{eq:equality-data} they are isomorphisms at the generic point. In
codimension one their duals, twisted by $\overline L$, give inclusions
\[
 \bigl(\overline L\otimes(L^p)^\vee\bigr)^{\vee\vee}
 \hookrightarrow \Sym^p\Omega_S^1(\log D).
\]
The divisor associated with the torsion cokernel in codimension one
is $B_p$. By
\eqref{eq:each-slope-equality} these inclusions have equal-rank
source and target of the same $H$-slope; hence $B_p H^{b-1}=0$.
If $H$ is ample, $B_p=0$, so the original iterated maps are
isomorphisms in codimension one. Reflexivity of both sides makes
them isomorphisms on $S$, proving \eqref{eq:graded-reflexive}.
The nef and big case will be used in Section~\ref{sec:canonical-model-equality}.
\end{proof}

\begin{remark}
The rank condition \eqref{eq:equality-data} says that the
graded algebra associated with the generated Higgs
subsystem at the generic point is
\[
 A_L\simeq
 \mathbb C(S)[x_1,\dots,x_b]/
 (x_1,\dots,x_b)^{N+1}.
\]
\end{remark}

\begin{remark}
\label{rem:compact-ball-equality}
The standard ball-uniformizing model realizes these numerical and
Higgs-theoretic equalities. Let
$
 S=\bbB^b/\Gamma
$
be a smooth compact unitary Shimura ball quotient, with $\Gamma$ a
torsion-free cocompact arithmetic lattice of unitary type. After
passing to a finite level cover, choose the standard complex factor of
the polarized uniformizing variation whose highest Hodge piece is a line
bundle $A$. It satisfies
\[
 A^{\otimes(b+1)}\simeq K_S;
\]
see \cite[Section~7]{ViehwegZuo} and
\cite[Proposition~6.17]{MoellerViehwegZuo}. For its $N$-th symmetric
power the highest Hodge line is $A^{\otimes N}$, the generated graded
pieces are
\[
 A^{\otimes N}\otimes\Sym^pT_S,
 \qquad 0\leq p\leq N,
\]
up to the standard nonzero rescaling of the graded Higgs maps. Hence
\[
 \rk L^p=\binom{b+p-1}{p},
 \qquad
 c_1(A^{\otimes N})K_S^{b-1}
 =\frac{N}{b+1}K_S^b.
\]
Thus the standard ball-uniformizing variation attains equality in
Proposition~\ref{prop:equality}. Lemma~\ref{lem:symmetric-higgs}
identifies the associated symmetric-power Higgs bundle.
\end{remark}


\subsection{Global Higgs subsystems}

The proposition above determines the graded pieces at the generic
point. We now make this description global. The issue is to show
that the Higgs subsystem is the canonical Higgs bundle of a polarized
subvariation. We first obtain a flat splitting from the degree-zero
condition, and then remove the auxiliary boundary.

\begin{lemma}\label{lem:boundary-flat-splitting}
Let $Y$ be a smooth projective variety of dimension $d\ge2$ and
$A$ an ample Cartier divisor on $Y$. Let $D_0\subseteq E_0$ be
reduced divisors, with $D_0$ simple normal crossing. Suppose that
there is a closed algebraic subset $Z_0\subset Y$ of codimension at least two
such that $E_0$ is simple normal crossing on $V:=Y\setminus Z_0$,
and put $U:=V\setminus E_0$. Let $(\cH_*,\theta)$ be the canonical
parabolic Higgs bundle on $(V,E_0|_V)$ associated with a polarized
pure complex variation of Hodge structure on $U$, and let $\cH_0$
be its index-zero term.

Suppose that a locally free graded logarithmic Higgs bundle
$(\cF,\theta_{\cF})$ on $(Y,D_0)$ admits a generically injective
Higgs morphism preserving the gradings up to a fixed shift,
\[
 \iota:(\cF,\theta_{\cF})|_V\longrightarrow(\cH_0,\theta)
\]
such that
\begin{equation}\label{eq:boundary-removal-degree}
 c_1(\cF)\cdot A^{d-1}=0.
\end{equation}
Here $\theta_{\cF}$ is viewed as an $E_0$-logarithmic Higgs field
via the natural inclusion of logarithmic cotangent bundles on $V$.
Then $\iota(\cF|_U)$ is the Higgs bundle of a polarized direct summand
$\mathbb M$ of the ambient variation on $U$. If $(\cN_*,\theta_{\cN})$
is its canonical parabolic Higgs bundle on $(V,E_0|_V)$, then
$\iota$ induces an isomorphism
\[
 (\cF,\theta_{\cF})|_V\xrightarrow{\ \simeq\ }
 (\cN_0,\theta_{\cN})
\]
of graded $E_0$-logarithmic Higgs bundles (up to the fixed shift),
and all parabolic weights of $\mathbb M$ along $E_0|_V$ are zero.
\end{lemma}

\begin{proof}
We use the curve restriction argument of
\cite[proof of Proposition~5.1]{Mochizuki}. For $k\gg0$, choose a
smooth complete-intersection curve $C$ of $d-1$ members of $|kA|$,
avoiding $Z_0$ and the intersections of the components of $E_0|_V$,
and meeting $E_0$ transversally. By Bertini and jet separation, we may
prescribe a point and a tangent line in $U$, or a smooth point of
$E_0|_V$ outside the other components and a transverse tangent line.
We may impose an additional point in the full-rank locus of $\iota$
in $U$, so that $\iota|_C$ is generically injective.

The canonical parabolic Higgs bundle of the restricted variation is
$(\cH_*,\theta)|_C$, with Higgs field composed with the natural map to
$\Omega_C^1(\log(C\cap E_0))$. Indeed, the Deligne extensions commute
with transverse restriction by the residue characterization, and the
Hodge filtrations in these extensions restrict to subbundles by
\cite[Theorem~A]{DengNilpotent}. They therefore coincide with the
canonical filtrations on $C$, by uniqueness of the extension as
subbundles. Theorem~A and Theorem~2.5 of the same paper identify the
associated graded parabolic bundles with the metric prolongations.

Let $F_C=\cF|_C$ and let $M_C$ be the saturation of $\iota(F_C)$ in
$\cH_0|_C$, with the induced parabolic structure $M_{C,*}$. Saturation
preserves the grading and Higgs invariance, since the quotient by
$M_C$ is torsion-free. By Simpson's theorem on
curves, in the form of \cite[Proposition~2.8]{Mochizuki}, and our
weight convention \eqref{eq:prelim-parabolic-degree},
\[
 0=\deg F_C=k^{d-1}c_1(\cF)A^{d-1}
 \leq\deg M_C
 \leq\operatorname{par}\!\deg(M_{C,*})\leq0.
\]
The first inequality measures the length of the saturation quotient,
and the second the sum of the nonnegative parabolic weights of
$M_{C,*}$, counted with multiplicities. Hence $\iota(F_C)=M_C$ and all induced weights
are zero. The equality case of the harmonic bundle degree formula
(\cite[proof of Proposition~5.1]{Mochizuki}) implies that the image on
$C\setminus E_0$ is an orthogonal harmonic direct summand; its
orthogonal projection for the Hodge metric $h$ is flat.

Taking such curves through arbitrary points of $U$ shows that
$\iota(\cF|_U)$ is a subbundle. Let $P$ denote its $h$-orthogonal
projection. Given $x\in U$ and $0\ne v\in T_x^{1,0}U$, take $C$
tangent to $\mathbb Cv$ at $x$. Since $P|_{C\setminus E_0}$ is the
curvewise orthogonal projection, $\nabla_vP=\nabla_{\bar v}P=0$ for
the induced flat connection on endomorphisms. Thus $\nabla P=0$.
The image and kernel are Hodge graded, so the splitting is also
orthogonal for the polarization, which on each Hodge summand is a
signed Hodge metric. This gives the polarized direct summand $\mathbb M$ on $U$.

The canonical extensions are additive, hence the splitting induces
$\cH_*=\cN_*\oplus\cN'_*$. The component of $\iota$ in $\cN'_0$
vanishes on $U$, and thus on $V$. We obtain a morphism
$\cF|_V\to\cN_0$ of graded logarithmic Higgs bundles. On a curve
transverse to a general point of each boundary component, its image
is saturated in $\cH_0|_C$ and has the same rank as $\cN_0|_C$.
It therefore equals $\cN_0|_C$, since the quotient of the latter by
the image is torsion and injects into a torsion-free sheaf. The degree
calculation also shows that
all weights of $\cN_*|_C$, and hence the weights along that component,
are zero. The morphism $\cF|_V\to\cN_0$ is an isomorphism in
codimension one, and hence everywhere by reflexivity
(\cite[Proposition~1.6]{HartshorneReflexive}).
\end{proof}


\begin{lemma}
\label{lem:boundary-zero-residue}
Let $\mathbb M$ be a polarized complex variation of Hodge structure
on a punctured disk $\Delta^*$. If its canonical parabolic Higgs
bundle has only zero parabolic weights and its logarithmic Higgs
residue at the origin is zero, then its local monodromy is the
identity and $\mathbb M$ extends across the origin as a polarized
complex variation of Hodge structure.
\end{lemma}

\begin{proof}
Zero parabolic weights imply unipotent local monodromy, so the
Hodge metric defines a tame nilpotent harmonic bundle with trivial
parabolic structure. Mochizuki's conjugacy-class invariance for
residues of the canonical logarithmic $\lambda$-connections
\cite[Corollaries~5.5--5.6, p.~499]{MochizukiNilpotent} identifies
the conjugacy class of the Higgs residue at $\lambda=0$ with that
of the flat connection residue at $\lambda=1$. Since the former
is zero, the latter is zero in the Deligne lattice; hence the
local monodromy is the identity.
With trivial monodromy the untwisted period map is the period map
itself. By \cite[Theorem~B(i), (iii)]{DengNilpotent}, it extends
holomorphically to the compact dual and the limiting filtration
lies in the period domain (the nilpotent orbit is constant).
Horizontality extends by holomorphicity, giving a polarized
complex variation on $\Delta$.
\end{proof}


\begin{lemma}\label{lem:boundary-removal}
Under the hypotheses of Lemma~\ref{lem:boundary-flat-splitting},
the polarized flat direct summand $\mathbb M$ extends to a polarized
complex variation on $Y\setminus D_0$. Its canonical zero-index
Higgs bundle on $(Y,D_0)$ is $(\cF,\theta_{\cF})$, and all its
parabolic weights along $D_0$ are zero. Writing $\cF_*$ for the
induced parabolic Higgs bundle, one has
\begin{equation}\label{eq:boundary-removal-chern}
 \operatorname{par}\ch_2(\cF_*)\cdot A^{d-2}
 =\ch_2(\cF)\cdot A^{d-2}=0,
 \qquad c_1(\cF)^2\cdot A^{d-2}=0.
\end{equation}
In particular, $c_1(\cF)\equiv0$. If $D_0=\varnothing$, all
rational Chern classes of $\cF$ vanish.
\end{lemma}

\begin{proof}
By Lemma~\ref{lem:boundary-flat-splitting}, the canonical parabolic
Higgs bundle $(\cN_*,\theta_{\cN})$ of $\mathbb M$ on $(V,E_0|_V)$
has zero weights and its zero-index term is identified, as a
logarithmic Higgs bundle, with $(\cF,\theta_{\cF})|_V$. For every
component $E_i$ of $E_0$ not contained in $D_0$, the residue of
$\theta_{\cN}$ vanishes along $E_i|_V$, because $\theta_{\cF}$ has
logarithmic poles only along $D_0$. Restricting to a transverse
punctured disk at a smooth point of $E_i$ outside the other
components and using Lemma~\ref{lem:boundary-zero-residue} gives
trivial local monodromy about $E_i$.

We first extend $\mathbb M$ over $V\setminus D_0$. Near any
point of $(E_0\cap V)\setminus D_0$, take a coordinate polydisk
$P=\Delta^d\subset V\setminus D_0$ in which the boundary is
$t_1\cdots t_s=0$. The monodromies of the coordinate meridians
are trivial by the preceding argument (equivalently, compute
each on a transverse disk with the other coordinates nonzero).
Thus the local system on $P^*:=(\Delta^*)^s\times\Delta^{d-s}$
is trivial. In a flat trivialization the single-valued horizontal
period map $\Phi:P^*\to\mathscr D$ extends holomorphically to
$\overline\Phi:P\to\check{\mathscr D}$ by
\cite[Theorem~B(i)]{DengNilpotent}. For any point $x\in P\setminus P^*$,
choose a small holomorphic disk through $x$ whose punctured disk
lies in $P^*$, for example by varying all vanishing coordinates
linearly while fixing the others. The restricted variation has
trivial monodromy, so \cite[Theorem~B(iii)]{DengNilpotent} implies
that its limiting filtration $\overline\Phi(x)$ lies in
$\mathscr D$. The extension is horizontal by holomorphicity. These local
extensions glue by uniqueness.

Put $B:=Y\setminus D_0$ and $\Sigma:=Z_0\cap B$. The variation
now defined on $B\setminus\Sigma$ extends uniquely to $B$ by the
extension theorem for polarized variations across analytic subsets
of codimension at least two
\cite[Proposition~4.1]{Schmid}; for the complex version, see
\cite[Definition~4.1 and proof of Lemma~9.4]{PareschiPopaSchnell}.
Indeed, reindex the complex Hodge pieces as types $(p,-p)$ and
normalize the flat Hermitian polarization $Q$ so that $(-1)^p Q$
is positive on the piece of index $p$. On the underlying real
local system the real part of $Q$ gives a weight-zero real
polarization, and the complexified Hodge decomposition is the
direct sum of the original decomposition and its conjugate, with
conjugate types interchanged. Multiplication by $i$ defines a
flat Hodge endomorphism $J$ satisfying $J^2=-\operatorname{id}$.
The local system and $J$ extend uniquely since removing $\Sigma$
does not change the fundamental group of the smooth manifold $B$.
Schmid's theorem extends the real Hodge filtration, and the extended
$J$ preserves it by holomorphicity. Its $i$-eigenspace recovers the
complex variation, with the original Hodge indexing and polarization.

Let $(\cM_*,\theta_{\cM})$ be its canonical parabolic Higgs bundle
on $(Y,D_0)$. Its zero-index term $\cM_0$ is locally free by
\cite[Theorem~A]{DengNilpotent}. On $V$, the canonical extension
of the variation from $V\setminus D_0$ is also the zero-index
extension along $E_0|_V$: along the additional components the
flat connection and the Hodge filtration are nonsingular. More
explicitly, the Deligne extension along $D_0|_V$ has zero
connection residues along the additional components, and hence
is the Deligne extension along $E_0|_V$ by uniqueness; the extended
Hodge filtrations agree by uniqueness as subbundles. In
particular, the canonical identification on $U$ gives
$\cM_0|_V\simeq\cN_0\simeq\cF|_V$, with Higgs compatibility.
Since both $\cF$ and $\cM_0$ are locally free, the isomorphism
and its inverse extend uniquely across $Z_0$ by reflexivity.
The Higgs compatibility also extends, as an identity of
holomorphic bundle morphisms. Thus $\cM_0\simeq\cF$ on $Y$.

The weights along $D_0$ are zero by
Lemma~\ref{lem:boundary-flat-splitting}, so the parabolic Chern
characters of $\cF_*\simeq\cM_*$ are the ordinary ones. The
characteristic-number vanishing in
\cite[Proposition~5.3]{Mochizuki} applies to the tame harmonic bundle
on the log-smooth pair $(Y,D_0)$, and gives both vanishings in
\eqref{eq:boundary-removal-chern}. By
\eqref{eq:boundary-removal-degree}, $c_1(\cF)A^{d-1}=0$; the Hodge
index theorem and $c_1(\cF)^2 A^{d-2}=0$ imply
$c_1(\cF)\equiv0$.

Finally, if $D_0=\varnothing$, the variation is defined on all
of $Y$. Its underlying flat bundle $\mathscr E_{\mathbb M}$ has
vanishing positive-degree rational Chern classes. Since $\cF$ is
the associated graded of the Hodge filtration on this bundle,
additivity gives
\[
 \ch(\cF)=\ch(\mathscr E_{\mathbb M})
 =\rk(\mathscr E_{\mathbb M})\quad\text{in }H^{2*}(Y,\mathbb Q).
\]
Consequently all positive-degree rational Chern classes of
$\cF$ vanish as well.
\end{proof}

For $p\geq0$, let
\[
 \theta_{\mathrm{sym},p}:\Sym^p T_S(-\log D)
 \longrightarrow\Sym^{p+1}T_S(-\log D)
 \otimes\Omega_S^1(\log D)
\]
be the symmetric multiplication map induced by the identity of
$T_S(-\log D)$.

\begin{lemma}\label{lem:global-splitting}\label{lem:symmetric-higgs}
Assume the hypotheses of Proposition~\ref{prop:equality}, with $H$
ample and $b\geq2$.
The reflexive hull of the generated Higgs subsystem on
$S\setminus(E\cup Z)$ is the Higgs bundle of a polarized complex
subvariation which extends to $S\setminus D$.
Its canonical logarithmic Higgs bundle $\cM$ has zero parabolic weights
and satisfies
\begin{equation}\label{eq:global-graded}
 \cM\simeq\bigoplus_{p=0}^{N}
 \overline L\otimes\Sym^pT_S(-\log D)
\end{equation}
as graded vector bundles. Moreover,
\[
 c_1(\cM)\equiv0,\qquad
 \ch_2(\cM)\cdot H^{b-2}=0.
\]
Put $T=T_S(-\log D)$ and let $\cU=\cO_S\oplus T$ carry the
Higgs field $\vartheta(1)=\operatorname{id}_T\in T\otimes
\Omega_S^1(\log D)$, $\vartheta|_T=0$, with $\cO_S$ in degree zero
and $T$ in degree one. Write $\cS_N=\bigoplus_{p=0}^N\Sym^p T$ with
Higgs field $\theta_{\mathrm{sym}}$ given by symmetric multiplication.
Then
\begin{equation}\label{eq:symmetric-higgs}
 (\cM,\theta_{\cM})
 \simeq (\overline L,0)\otimes(\cS_N,\theta_{\mathrm{sym}})
 \simeq (\overline L,0)\otimes\Sym^N(\cU,\vartheta)
\end{equation}
as graded logarithmic Higgs bundles.
\end{lemma}

\begin{proof}
Put
\[
 T:=T_S(-\log D),\qquad
 \cF^p:=\overline L\otimes\Sym^pT,
 \qquad \cF:=\bigoplus_{p=0}^N\cF^p.
\]
By Proposition~\ref{prop:equality}, ampleness of $H$ implies that
the reflexive extensions of the iterated Higgs maps are isomorphisms:
\begin{equation}\label{eq:global-iterated-isomorphism}
 \overline{\theta}^{(p)}:\cF^p\xrightarrow{\ \simeq\ }(L^p)^{\vee\vee}
 \qquad(0\le p\le N).
\end{equation}
Write $\overline{\theta}_p$ for the reflexive extension of
$\theta_p$. We use the iterated Higgs maps defined by successive
contractions, without factorial normalization. Associativity of
the resulting symmetric-algebra action gives
\begin{equation}\label{eq:higgs-action-compatibility}
 \overline{\theta}_p\circ\overline{\theta}^{(p)}
 = (\overline{\theta}^{(p+1)}\otimes\operatorname{id})\circ
 (\operatorname{id}_{\overline L}\otimes\theta_{\mathrm{sym},p})
 \qquad(0\le p<N).
\end{equation}
These maps define a logarithmic Higgs field $\theta_{\cF}$
on $\cF$ with poles along $D$.

On $V=S\setminus Z$, let $\cH_0$ be the zero-index Higgs bundle
of $\Gr_{w_0}^W\cV$. The inclusions
$L^p\subset\cH_0^{w-p}$ and
\eqref{eq:global-iterated-isomorphism} induce, by reflexive
extension, a morphism
\[
 (\cF,\theta_{\cF})|_V\longrightarrow(\cH_0,\theta).
\]
It is a generically injective morphism of graded Higgs sheaves:
its degree-$p$ piece maps into the Hodge-graded piece of index
$w-p$, and Higgs compatibility follows from
\eqref{eq:higgs-action-compatibility}.
Moreover,
\[
 c_1(\cF)H^{b-1}=c_1(\cL)H^{b-1}=0.
\]
Apply Lemma~\ref{lem:boundary-removal} with
$Y=S$, $A=H$, $D_0=D$ and $E_0=E$.
The canonical Higgs bundle of the extended flat summand is
$\cF$, proving \eqref{eq:global-graded} and the Chern-class
vanishing.

The first isomorphism in \eqref{eq:symmetric-higgs} is given by
\eqref{eq:global-iterated-isomorphism}--\eqref{eq:higgs-action-compatibility}.
In the standard symmetric-power construction the degree-$p$ Higgs
map is $(N-p)\theta_{\mathrm{sym},p}$, from differentiating the
$N-p$ factors in $\cO_S$. Multiplying degree $p$ by $(N-p)!/N!$
defines the second Higgs isomorphism (from the standard symmetric
power to $\cS_N$), since the consecutive scalars satisfy
$c_{p+1}(N-p)=c_p$.
\end{proof}

\subsection{Symmetric powers and Chern classes}

We recall the standard Chern-class identities for symmetric powers.

\begin{lemma}\label{lem:chern}
Let $T$ be a rank-$b$ vector bundle and $M$ a line bundle. Put
\[
 \cE_{N,M}:=\bigoplus_{p=0}^{N}M\otimes\Sym^p T
 \simeq M\otimes\Sym^N(\cO\oplus T),\qquad
 R:=\binom{b+N}{b}.
\]
For a vector bundle $G$ of rank $r$, write
$\Delta(G):=2r c_2(G)-(r-1)c_1(G)^2$.
Set $s_1=c_1(T)$ and $a=c_1(M)+Ns_1/(b+1)$. Then
\begin{equation}\label{eq:ch1}
 \ch_1(\cE_{N,M})=Ra,
\end{equation}
\begin{equation}\label{eq:symmetric-discriminant}
 \frac{\Delta(\cE_{N,M})}{R^2}
 =\frac{N(N+b+1)}{(b+1)^2(b+2)}
 \bigl(2(b+1)c_2(T)-b s_1^2\bigr),
\end{equation}
and, equivalently,
\begin{equation}\label{eq:ch2}
 \ch_2(\cE_{N,M})=\frac{R}{2}a^2+
 \frac{RN(N+b+1)}{2(b+1)(b+2)}
 \left(\frac{b}{b+1}s_1^2-2c_2(T)\right).
\end{equation}
\end{lemma}

\begin{proof}
For a rank-$r$ bundle $G$, put $R_N=\binom{N+r-1}{r-1}$ and
write $x_1,\dots,x_r$ for its formal Chern roots. By the splitting
principle the roots of $\Sym^N G$ are $y_\alpha=\sum_i\alpha_i x_i$,
indexed by $\alpha\in\mathbb Z_{\geq0}^r$ with $|\alpha|=N$.
Their mean is $N\bar x$, where $\bar x=r^{-1}\sum_i x_i$. The
identity
\[
 \sum_{|\alpha|=N}(\alpha_i^2-\alpha_i\alpha_j)
 =\binom{N+r}{r+1}\qquad(i\ne j)
\]
follows by taking the coefficient of $t^N$ in
$t(1-t)^{-r-1}+t^2(1-t)^{-r-2}=t(1-t)^{-r-2}$.
Since $\sum_i(x_i-\bar x)=0$, it gives
\[
 \sum_\alpha(y_\alpha-N\bar x)^2
 =\binom{N+r}{r+1}\sum_i(x_i-\bar x)^2.
\]
Using $\Delta(G)=-r\sum_i(x_i-\bar x)^2$, we obtain the standard
symmetric-power identities
\[
 \frac{c_1(\Sym^N G)}{R_N}=\frac{N}{r}c_1(G),\qquad
 \frac{\Delta(\Sym^N G)}{R_N}
 =\binom{N+r}{r+1}\frac{\Delta(G)}r.
\]
Apply these formulas with $G=\cO\oplus T$,
$r=b+1$, using
\[
 \frac{1}{r R_N}\binom{N+r}{r+1}
 =\frac{N(N+r)}{r^2(r+1)}.
\]
Twisting by $M$ adds $Rc_1(M)$ to the first Chern class and leaves
the discriminant unchanged. Since $c_i(\cO\oplus T)=c_i(T)$ for
$i=1,2$, this gives \eqref{eq:ch1} and
\eqref{eq:symmetric-discriminant}. Finally use
$\Delta(\cE_{N,M})=c_1(\cE_{N,M})^2-2R\ch_2(\cE_{N,M})$
to obtain \eqref{eq:ch2}.
\end{proof}

\begin{proof}[Proof of Theorem~\ref{thm:intro-equality}]
Proposition~\ref{prop:equality} gives the rank assertions. By
Lemma~\ref{lem:global-splitting},
\[
 \cM\simeq\overline L\otimes\Sym^N(\cO_S\oplus T),\qquad
 T=T_S(-\log D),
\]
with $c_1(\cM)\equiv0$ and $\ch_2(\cM)H^{b-2}=0$. In particular,
$\Delta(\cM)H^{b-2}=0$. By \eqref{eq:symmetric-discriminant}
and $N\geq1$, we have
\begin{equation}\label{eq:T-MY}
 \bigl(2(b+1)c_2(T)-b c_1(T)^2\bigr)H^{b-2}=0.
\end{equation}
Since $T$ is the dual of $\Omega_S^1(\log D)$, duality preserves
$c_2$ and $c_1^2$, so this is exactly \eqref{eq:intro-MY}.
\end{proof}

\begin{remark}\label{rem:equality-numerical}
By Lemma~\ref{lem:global-splitting}, $c_1(\cM)\equiv0$.
Using \eqref{eq:ch1} and $c_1(T_S(-\log D))=-H$, this is
\[
 c_1(\overline L)\equiv\frac{N}{b+1}H.
\]
Here $\equiv$ denotes numerical equivalence of divisor classes.
\end{remark}

\subsection{Ball uniformization}

We now turn the Miyaoka--Yau equality into a uniformization result.
The uniformizing Higgs bundle is stable. The residue calculation
then shows that the boundary components are disjoint. Deng's theorem
gives a finite-volume ball quotient, and adjunction removes the
boundary in the ample case.

\begin{lemma}
\label{lem:uniformizing}
Let $(S,D)$ be log smooth of dimension $b$, assume that
$H$ is ample and $\Omega_S^1(\log D)$ is
$\mu_H$-semistable. Consider
\[
 \cE_{\mathrm{unif}}
 :=
 \Omega_S^1(\log D)\oplus\cO_S
\]
with logarithmic Higgs field
\[
 \theta_{\mathrm{unif}}(a,c)=(0,a).
\]
Then
$
 (\cE_{\mathrm{unif}},\theta_{\mathrm{unif}})
$
is $\mu_H$-stable.
\end{lemma}

\begin{proof}
Write
\[
 \Omega:=\Omega_S^1(\log D),
 \qquad
 \cE:=\Omega\oplus\cO_S.
\]
Let
$
 \cF\subsetneq\cE
$
be a nonzero saturated Higgs subsheaf, and set
\[
 \cB:=\operatorname{im}(\cF\to\Omega),
 \qquad
 s:=\rk\cB.
\]

Assume first $s>0$. At the generic point choose
$(a,c)\in\cF_\eta$ with $a\neq0$. Higgs invariance gives
\[
 (0,1)\otimes a
 =
 \theta_{\mathrm{unif}}(a,c)
 \in
 \cF_\eta\otimes\Omega_\eta.
\]
Choose $\lambda\in\Omega_\eta^\vee$ with $\lambda(a)=1$ and contract
the second tensor factor. Then
\[
 (0,1)\in\cF_\eta.
\]
Since $\cF$ is saturated, the image of $\cO_S$ in
$\cE/\cF$ is torsion and hence zero. Thus
$
 \cO_S\subset\cF,
$
and there is an exact sequence
\[
 0\to\cO_S\to\cF\to\cB\to0.
\]
Since $\cF$ is proper and saturated, $s<b$. Semistability of $\Omega$
gives
\[
 c_1(\cB)\cdot H^{b-1}
 \leq
 \frac{s}{b}H^b.
\]
Therefore
\[
 \mu_H(\cF)
 \leq
 \frac{s}{b(s+1)}H^b
 <
 \frac{1}{b+1}H^b
 =
 \mu_H(\cE).
\]

If $s=0$, then $\cF$ is a rank-one subsheaf of $\cO_S$, hence
\[
 c_1(\cF)\cdot H^{b-1}\leq0
 <
 \frac{1}{b+1}H^b
 =
 \mu_H(\cE).
\]
Thus every proper saturated Higgs subsheaf has smaller slope.
\end{proof}

\begin{proof}[Proof of Corollary~\ref{cor:intro-ball}]
There are three steps. We first show that distinct components of $D$
are disjoint. The
variation of Lemma~\ref{lem:global-splitting} gives a tame nilpotent
harmonic bundle with trivial parabolic structure on $(S,D)$.
Suppose that two components meet, and choose a point $x$ of their
intersection outside all other components (possible since $D$ is
simple normal crossing). In local coordinates for $D$, let
$v_1=z_1\partial_{z_1}$ and $v_2=z_2\partial_{z_2}$
denote the corresponding independent vectors in the fiber $T_x$
of $T=T_S(-\log D)$, and let $R_1,R_2$ be the Higgs residues on
$\cM_x$. Under the first identification of
\eqref{eq:symmetric-higgs}, $R_i$ acts by multiplication by $v_i$
in the truncated symmetric algebra. In particular, for $t>0$,
\[
 (R_1+tR_2)^{N+1}=0,\qquad
 \operatorname{Im}(R_1+tR_2)^N
 =\overline L_x\otimes\mathbb C(v_1+tv_2)^N.
\]
The image on the right is a line in the degree-$N$ summand and
varies with $t$: two such powers are proportional only when the
vectors in $T_x$ are proportional (by unique factorization in
$\Sym^\bullet T_x$).
For a nilpotent operator $R$ with $R^{N+1}=0$, the weight
filtration centered at zero satisfies $W_{-N}(R)=\operatorname{Im}R^N$,
as is seen on Jordan blocks. By Mochizuki's theorem on the constancy
of the weight filtration on the positive cone of nilpotent residues
\cite[Theorem~7.1, p.~530]{MochizukiNilpotent},
$W_{-N}(R_1+tR_2)$ is independent of $t>0$, a contradiction. Thus $D$ is smooth, with
possibly several disjoint components, or empty.

We next apply the uniformization criterion. By
\cite[Theorem~C]{GuenanciaTaji}, the logarithmic tangent
bundle and hence its dual are $\mu_H$-semistable.
Lemma~\ref{lem:uniformizing} makes the logarithmic Higgs bundle
$(\Omega_S^1(\log D)\oplus\cO_S,\theta_{\rm unif})$ stable,
in particular polystable with respect to the ample class $H$.
Theorem~\ref{thm:intro-equality} gives exactly the Chern equality
in \cite[Theorem~A]{DengBall}. If $D$ is nonempty, Deng's theorem
therefore identifies $S$ with the smooth toroidal compactification
of a finite-volume ball quotient. Each component $D_i$ admits a
finite \'etale cover by an abelian variety, so $K_{D_i}\equiv0$.
It remains to exclude the boundary. By adjunction and disjointness,
\[
 K_{D_i}=(K_S+D_i)|_{D_i}=H|_{D_i},
\]
which is ample, whereas $K_{D_i}\equiv0$. This is impossible because
$\dim D_i=b-1\geq1$.
Hence $D=\varnothing$. In the empty-boundary case,
the compact version of \cite[Theorem~A]{DengBall}, namely
\cite[Proposition~9.8]{Simpson1988}, gives the asserted compact
ball uniformization. The lattice is torsion-free because the
uniformization is a covering of the smooth manifold $S$.
\end{proof}

\begin{remark}
The Chern-class argument of Theorem~\ref{thm:intro-equality} applies
for $b\geq2$. For $b=1$, Theorem~\ref{thm:intro-main} gives the
sharp coefficient $N/2$.
\end{remark}

\subsection{Projective monodromy}
\label{sec:projective-monodromy}

The symmetric-power identification of the equality Higgs subsystem
also identifies its projective local system with the symmetric-power
representation of the uniformizing lattice.

\begin{proof}[Proof of Corollary~\ref{cor:intro-projective-monodromy}]
By Corollary~\ref{cor:intro-ball}, $D=\varnothing$ and $S$ is
projective. Hence the compact nonabelian Hodge correspondence applies.
Lemma~\ref{lem:global-splitting} gives a harmonic direct summand
$\mathbb M$ with Higgs bundle $(\cM,\theta_{\cM})$.
Here $\mathbb P(\cE,\theta)$ denotes the associated
projective $PGL_{\rk\cE}$-Higgs bundle.
The symmetric Higgs identity \eqref{eq:symmetric-higgs} gives
\begin{equation}\label{eq:projective-higgs-symmetric}
 \mathbb P(\cM,\theta_{\cM})
 \simeq
 \mathbb P\Sym^N(\cO_S\oplus T_S,\vartheta).
\end{equation}
The right-hand side is the $N$-th symmetric power of the
projective uniformizing Higgs bundle
\cite[Section~7]{ViehwegZuo}. Both sides of
\eqref{eq:projective-higgs-symmetric} arise from projectively flat
harmonic bundles.
The uniqueness and functoriality of compact nonabelian Hodge theory
for $PGL_{R_N}$ \cite{SimpsonHiggs} identify their projective flat
bundles. Projectivization removes the factor $\overline L$. Hence
\[
 \mathbb P\rho_{\mathbb M}\simeq\rho_N\circ\rho_{\rm unif}.
\]
\end{proof}


\subsection{Weight-one variations and the length inequality}
\label{sec:weight-one}

We apply the preceding results to the determinant of the highest Hodge
bundle of a weight-one variation. Let $(S,D)$ be a smooth projective
log pair of dimension $b$, and assume that $H=K_S+D$ is nef and big.
Let $\mathbb V$ be a polarized complex variation of Hodge structure
of type $(1,0),(0,1)$ on $S\setminus D$ with unipotent local monodromies
along $D$. Write $(\cE^{1,0}\oplus\cE^{0,1},\theta)$ for its canonical
logarithmic Higgs bundle, and put
\[
 h=\rk\cE^{1,0},\qquad h'=\rk\cE^{0,1},\qquad
 \mu_H(\mathbb V)=\mu_H(\cE^{1,0})-\mu_H(\cE^{0,1}).
\]
We assume $h,h'>0$.

The $h$-th exterior power of $\mathbb V$ has highest Hodge line
$L=\det\cE^{1,0}$. Write $\cL=\bigoplus_{p=0}^{m}L^p$ for the
subsystem generated by $L$ in its logarithmic Higgs bundle. Thus
\[
 L^p=\operatorname{Im}\left(
 L\otimes\Sym^p T_S(-\log D)
 \longrightarrow
 \bigwedge^{h-p}\cE^{1,0}\otimes\bigwedge^p\cE^{0,1}\right).
\]
The length $\zeta=\zeta(\mathbb V)$ of M\"oller--Viehweg--Zuo
\cite[\S1.2]{MoellerViehwegZuo}, or equivalently of
\cite[Definition~2.24]{CostantiniGrebTamborini}, is the largest $p$
for which this map is nonzero. In particular, $m=\zeta$.

\begin{proposition}\label{prop:weight-one-length}
In the above setting,
\begin{equation}\label{eq:weight-one-slope-length}
 \frac{hh'}{h+h'}\mu_H(\mathbb V)
 =c_1(L)H^{b-1}
 \leq\frac{e\zeta}{b(e+1)}H^b
 \leq\frac{\zeta}{b+1}H^b,
\end{equation}
where $e=\rk L^1$. In particular, under the Arakelov equality
$\mu_H(\mathbb V)=\mu_H(\Omega_S^1(\log D))$, one has
\begin{equation}\label{eq:weight-one-length-bound}
 \zeta\geq\frac{hh'(b+1)}{b(h+h')}.
\end{equation}
\end{proposition}

\begin{proof}
Unipotent local monodromies give zero parabolic weights. The vanishing
of the first parabolic Chern class of the Higgs bundle of $\mathbb V$
therefore gives
\[
 h\mu_H(\cE^{1,0})+h'\mu_H(\cE^{0,1})=0.
\]
Consequently $c_1(L)H^{b-1}=hh'\mu_H(\mathbb V)/(h+h')$.
The inequalities in \eqref{eq:weight-one-slope-length} follow from
Corollary~\ref{cor:effective-hodge-bound} and $e\leq b$.
Under the Arakelov equality, $\mu_H(\mathbb V)=H^b/b$, so
\eqref{eq:weight-one-length-bound} follows from $H^b>0$.
\end{proof}

The inequality \eqref{eq:weight-one-length-bound} is the length
inequality of \cite[Lemma~7.2]{MoellerViehwegZuo} and
\cite[Proposition~5.2\textup{(i)}]{CostantiniGrebTamborini}.
Here the estimate on the Hilbert function gives the inequality
without requiring stability of $\Sym^p\Omega_S^1(\log D)$.

\begin{corollary}\label{cor:weight-one-ball}
In the setting of Proposition~\ref{prop:weight-one-length}, assume
$b\geq2$ and that $H$ is ample. If
\begin{equation}\label{eq:weight-one-double-equality}
 \mu_H(\mathbb V)=\frac{H^b}{b},\qquad
 \zeta=\frac{hh'(b+1)}{b(h+h')},
\end{equation}
then $D=\varnothing$ and $S$ is a smooth compact ball quotient.
The subsystem generated by $L=\det\cE^{1,0}$ is the Higgs bundle
of a polarized direct summand of $\bigwedge^h\mathbb V$, with
\[
 \cM\simeq L\otimes\Sym^\zeta(\cO_S\oplus T_S).
\]
Its projective monodromy is the $\zeta$-th symmetric power of the
ball-uniformizing monodromy as in
Corollary~\ref{cor:intro-projective-monodromy}.
\end{corollary}

\begin{proof}
The two equalities in \eqref{eq:weight-one-double-equality} give
\[
 c_1(L)H^{b-1}=\frac{\zeta}{b+1}H^b.
\]
In particular $\zeta\geq1$. We apply Theorem~\ref{thm:intro-equality}
to $\bigwedge^h\mathbb V$ with $N=m=\zeta$.
Corollary~\ref{cor:intro-ball}, Lemma~\ref{lem:global-splitting} and
Corollary~\ref{cor:intro-projective-monodromy} give the assertions.
\end{proof}

For comparison with the canonical models in
\cite{CostantiniGrebTamborini}, we record the reflexive version of the
numerical argument. Let $(Y,B)$ be a normal projective log-canonical
pair with reduced boundary, and suppose that $H_Y=K_Y+B$ is nef,
big and semiample. Write $T_Y(-\log B)$ for the reflexive logarithmic
tangent sheaf. Suppose that $\mathbb V$ is a weight-one polarized
complex variation on $Y\setminus B$ with unipotent local monodromies
in the sense of \cite[Definition~2.22]{CostantiniGrebTamborini}.
Assume the Hodge ranks are positive as above. Use reflexive extensions
from the snc locus to define $\cE^{1,0}$, $\cE^{0,1}$,
$L=\det\cE^{1,0}$ and $L^p$. For reflexive sheaves, $c_1$ denotes
the Weil divisor class of the reflexive determinant, and degrees are
computed by intersection with $H_Y^{b-1}$. Write $\Sym^{[p]}$ for the
reflexive hull of the $p$-th symmetric power.
The same inequalities \eqref{eq:weight-one-slope-length} and
\eqref{eq:weight-one-length-bound} hold with $H_Y$ in place of $H$.
Indeed, by \cite[Theorems~2.19 and~4.1\textup{(i)}]{CostantiniGrebTamborini},
the logarithmic cotangent sheaf is semistable and the reflexive
logarithmic Higgs sheaf of a polarized variation has degree zero
and is Higgs semistable. Its exterior-power variation has the same
properties, so the generated subsystem has nonpositive degree. Semistability of the reflexive symmetric powers follows
from \cite[Proposition~2.17]{CostantiniGrebTamborini}. Dualizing the
iterated maps in codimension one as in
Proposition~\ref{prop:Shentu-proof} gives the same slope estimate
\eqref{eq:Shentu-summed}. Lemmas~\ref{lem:symmetric} and
\ref{lem:mean-degree} concern the generic Higgs algebra and apply
unchanged. Thus the numerical proof of Proposition~\ref{prop:equality}
also applies: if \eqref{eq:weight-one-double-equality} holds, then
\[
 \rk L^p=\binom{b+p-1}{p},\qquad c_1(\cL)H_Y^{b-1}=0,
\]
and the determinant divisors of the reflexive iterated maps have
zero $H_Y$-degree. If $H_Y$ is ample, these maps give isomorphisms
\begin{equation}\label{eq:weight-one-reflexive}
 (L^p)^{\vee\vee}\simeq
 \bigl(L\otimes\Sym^{[p]}T_Y(-\log B)\bigr)^{\vee\vee}
 \qquad(0\leq p\leq\zeta).
\end{equation}

\begin{theorem}\label{thm:weight-one-canonical}
Let $Y$ be a normal projective variety of dimension $b\geq2$ with
canonical singularities and $K_Y$ ample. Let $\mathbb V$ be a polarized
complex variation of type $(1,0),(0,1)$ on $Y_{\rm reg}$ whose local
system extends to $Y$ and whose Hodge filtration extends by subbundles
of the associated flat bundle on $Y$. Assume the Hodge ranks $h,h'$
are positive. If
\eqref{eq:weight-one-double-equality} holds with $H=K_Y$, then $Y$ is
smooth and is a compact ball quotient.

In particular, in the compact setting of
\cite[Theorem~1.1]{CostantiniGrebTamborini}, suppose that every
non-unitary irreducible factor of the weight-one variation on the
canonical model satisfies \eqref{eq:weight-one-double-equality}.
Then the image of the period map is a totally geodesic ball quotient
in $\mathcal A_g$.
\end{theorem}

\begin{proof}
Let $\cM$ be the saturation of the subsystem generated by
$L=\det\cE^{1,0}$ inside the Higgs bundle of $\bigwedge^h\mathbb V$.
By the reflexive numerical argument above, $c_1(\cL)K_Y^{b-1}=0$.
Saturation adds only an effective divisorial class, whereas
\cite[Theorem~4.1\textup{(i)}]{CostantiniGrebTamborini} gives
$c_1(\cM)K_Y^{b-1}\leq0$. Hence equality holds and, by ampleness,
$\cM$ agrees in codimension one with the generated subsystem.
The saturated graded pieces are reflexive, so they are the reflexive
hulls in \eqref{eq:weight-one-reflexive}.

By \cite[Theorem~4.1\textup{(ii)}]{CostantiniGrebTamborini}, $\cM$
is a graded direct summand on $Y_{\rm reg}$. The splitting extends
by reflexivity to $Y$, since the ambient exterior-power Hodge bundles
are locally free. In degree one, \eqref{eq:weight-one-reflexive}
identifies this direct summand with $L\otimes T_Y$. As $L$ is invertible,
$T_Y$ is locally free. Since $Y$ has canonical, hence klt, singularities,
\cite[Theorem~6.1]{GKKPDifferentials} implies that $Y$ is smooth.
Corollary~\ref{cor:weight-one-ball} now applies.

For the last assertion, the canonical model and the descended family
are provided by \cite[Theorem~1.1]{CostantiniGrebTamborini}. Generic
finiteness of the period map guarantees a non-unitary factor, so the
first part of the theorem makes the canonical model smooth and
uniformized by the ball. On a compact ball quotient every symmetric
power of the cotangent bundle is stable with respect to the canonical
class, by the stability of irreducible homogeneous bundles
\cite[Lemma~3.5]{MoellerViehwegZuo}: the symmetric powers of the
cotangent representation of the isotropy group are irreducible.
The hypotheses of \cite[Proposition~2.4]{CostantiniGrebTamborini}
are therefore satisfied for the descended family. Its period image,
which equals the original period image, is a totally geodesic ball
quotient.
\end{proof}

Note that in the compact case of \cite[Theorem~1.2]{CostantiniGrebTamborini},
the stability of the reflexive symmetric powers of the cotangent sheaf
is thus a consequence of the two numerical equalities on the non-unitary
factors.

\section{The nef and big equality case}
\label{sec:canonical-model-equality}

We prove Theorem~\ref{thm:intro-nefbig-ball} in four steps. We first
locate the divisorial defects of the iterated Higgs maps
(Proposition~\ref{prop:geometric-arakelov-defect} and
Lemma~\ref{lem:exceptional-defects}). We then descend the
symmetric-power system to the regular locus of the canonical model
(Proposition~\ref{prop:reflexive-descent}). General surface sections
give the required Chern-class vanishing
(Lemma~\ref{lem:surface-flatness}). The Miyaoka--Yau equality and
Cadorel's theorem finish the proof.

Assume the hypotheses of
Theorem~\ref{thm:intro-nefbig-ball}. Thus $b\geq3$, equality holds in
\eqref{eq:intro-equality}, and
\[
 \phi:S\longrightarrow X,
 \qquad
 K_S+D=\phi^*K_X,
\]
is a birational contraction with $K_X$ ample,
$D=\operatorname{Exc}(\phi)_{\rm red}$, and
$\phi(D)=X_{\rm sing}$ finite. Put
\[
 U:=S\setminus D\simeq X_{\rm reg},
 \qquad j:X_{\rm reg}\hookrightarrow X.
\]
The identity $K_S+D=\phi^*K_X$ implies that
$(X,0)$ is log canonical and that every
$\phi$-exceptional prime divisor appearing
on the chosen log resolution $S$ has
discrepancy $-1$.
Since $X_{\rm sing}$ is finite, $X$ is
smooth in codimension two.
Thus the singularity hypotheses of Cadorel's uniformization theorem
\cite[Theorem~2]{Cadorel} are satisfied.
It remains to establish the Miyaoka--Yau equality on $X$.

\subsection{Divisorial cokernels}

\begin{proposition}
\label{prop:geometric-arakelov-defect}
Assume the Hodge-theoretic hypotheses of
Theorem~\ref{thm:intro-main}, with $H$ nef and big and
$N\ge1$. Suppose that the graded ranks satisfy
\begin{equation}\label{eq:geometric-maximal-growth}
 m=N,\qquad r_p=\binom{b+p-1}{p}
 \quad (0\le p\le N).
\end{equation}
Put $T:=T_S(-\log D)$ and
$R=\sum_{p=0}^{N}r_p=\binom{b+N}{b}$.
In codimension one, the iterated Higgs maps extend to
morphisms that are isomorphisms at the generic point
\[
 \overline{\theta}^{(p)}:\overline L\otimes\Sym^pT\longrightarrow(L^p)^{\vee\vee}.
\]
Let $B_p$ be the effective zero divisor of the determinant of
$\overline{\theta}^{(p)}$, with $B_0=0$. Then
\begin{equation}\label{eq:geometric-arakelov-defect}
\quad
 R\left(\frac{N}{b+1}H^b-c_1(L)\cdot H^{b-1}\right)
 =-c_1(\cL)\cdot H^{b-1}
   +\sum_{p=1}^{N}B_p\cdot H^{b-1}.\quad
\end{equation}
In particular,
\begin{equation}\label{eq:geometric-arakelov-clean}
 c_1(L)\cdot H^{b-1}\le\frac{N}{b+1}H^b.
\end{equation}
Equality holds if and only if
\begin{equation}\label{eq:geometric-defects-vanish}
 c_1(\cL)\cdot H^{b-1}=0,\qquad
 B_p\cdot H^{b-1}=0\quad(1\le p\le N).
\end{equation}
\end{proposition}

\begin{proof}
The map $\overline{\theta}^{(p)}$ is generically an isomorphism between sheaves of
equal rank. Taking determinants in codimension one gives the
effective divisor $B_p$ and
\[
 c_1(L^p)=r_pc_1(L)+c_1(\Sym^pT)+[B_p].
\]
As $\rk T=b$ and $c_1(T)=-H$,
\[
 c_1(\Sym^pT)=-\frac{pr_p}{b}H.
\]
The binomial identities
\[
 \sum_{p=0}^Nr_p=R,\qquad
 \sum_{p=0}^Npr_p=\frac{bN}{b+1}R
\]
give \eqref{eq:geometric-arakelov-defect} after summation.
The first term on the right of
\eqref{eq:geometric-arakelov-defect} is nonnegative since
$c_1(\cL)\cdot H^{b-1}\le0$; the remaining terms satisfy
$B_p\cdot H^{b-1}\ge0$ by nefness of $H$. Their sum is
nonnegative and vanishes exactly under
\eqref{eq:geometric-defects-vanish}.
\end{proof}

\begin{lemma}
\label{lem:exceptional-defects}
For every $0\leq p\leq N$, equality implies
\[
 m=N,\qquad e=b,\qquad
 \rk L^p=\binom{b+p-1}{p},
 \qquad
 c_1(\cL)H^{b-1}=0,
\]
and
\begin{equation}\label{eq:nef-each-slope-equality}
 \mu_H(L)-\mu_H(L^p)
 =p\,\mu_H\bigl(\Omega_S^1(\log D)\bigr).
\end{equation}
Moreover, the generic symmetric Higgs map gives an injection in
codimension one
\begin{equation}\label{eq:nef-defect-inclusion}
 \mathscr A_p:=
 \bigl(\overline L\otimes(L^p)^\vee\bigr)^{\vee\vee}
 \hookrightarrow
 \mathscr B_p:=\Sym^p\Omega_S^1(\log D),
\end{equation}
and the divisor associated with its torsion cokernel in codimension one
is $B_p$ from Proposition~\ref{prop:geometric-arakelov-defect}. This divisor is
$\phi$-exceptional. In particular,
\begin{equation}\label{eq:defect-null}
 B_p\cdot H^{b-1}=0,
 \qquad
 \operatorname{Supp}B_p\subset D.
\end{equation}
\end{lemma}

\begin{proof}
Proposition~\ref{prop:equality} applies because $H$ is nef and big.
It gives maximal ranks, vanishing total degree, and the individual
slope equalities \eqref{eq:nef-each-slope-equality}. Its proof
also gives \eqref{eq:nef-defect-inclusion} with determinant divisor
$B_p$ of zero $H$-degree. Equivalently, the exact identity of
Proposition~\ref{prop:geometric-arakelov-defect} shows that every
individual divisorial defect has zero $H$-degree.

To determine its support, let $B\subset S$ be a prime divisor
that is not $\phi$-exceptional. Then $\phi(B)$ is a prime divisor
on $X$, and the projection formula gives
\[
 B\cdot H^{b-1}
 =B\cdot(\phi^*K_X)^{b-1}
 =\phi(B)\cdot K_X^{b-1}>0,
\]
where the last inequality follows from the ampleness of $K_X$.
Since $B_p$ is effective and $B_p\cdot H^{b-1}=0$, every component
is $\phi$-exceptional. By the hypothesis on $D$, this proves
\eqref{eq:defect-null}.
\end{proof}

\subsection{Reflexive descent}

Define the reflexive tangent sheaf
\[
 \mathscr T_X:=j_*T_{X_{\rm reg}}
\]
and its reflexive symmetric powers by
\[
 \Sym^{[p]}\mathscr T_X
 :=\bigl(\Sym^p\mathscr T_X\bigr)^{\vee\vee}.
\]
Set
\[
 \overline L_X:=\bigl(\phi_*\overline L\bigr)^{\vee\vee},
 \qquad
 \overline{L^p}_X:=
 \bigl(\phi_*(L^p)^{\vee\vee}\bigr)^{\vee\vee}.
\]

\begin{proposition}
\label{prop:reflexive-descent}
For every $0\leq p\leq N$ there is a natural isomorphism
\begin{equation}\label{eq:reflexive-descent}
 \overline{L^p}_X
 \simeq
 \left(
 \overline L_X\otimes\Sym^{[p]}\mathscr T_X
 \right)^{\vee\vee}.
\end{equation}
On $X_{\rm reg}$ these isomorphisms identify the descended equality
subsystem with the standard symmetric-power Higgs system. If
\[
 \cG_X:=\bigoplus_{p=0}^N\overline{L^p}_X,
\]
then
\begin{equation}\label{eq:descended-total-degree-zero}
 c_1(\cG_X)\cdot K_X^{b-1}=0.
\end{equation}
\end{proposition}

\begin{proof}
By Lemma~\ref{lem:exceptional-defects}, the iterated maps are
isomorphisms in codimension one over $U=S\setminus D$. Both
sides of the extended maps are reflexive, so
\cite[Proposition~1.6]{HartshorneReflexive} gives the
isomorphisms
\begin{equation}\label{eq:upstairs-open-symmetric}
 \overline{\theta}^{(p)}|_U:\overline L|_U\otimes\Sym^pT_U
 \xrightarrow{\ \simeq\ }(L^p)^{\vee\vee}|_U.
\end{equation}
Via $U\simeq X_{\rm reg}$, these are the restrictions of the
asserted isomorphisms \eqref{eq:reflexive-descent}. The same
reflexive extension property extends them uniquely over the
normal variety $X$. Because \eqref{eq:upstairs-open-symmetric}
comes from the iterated Higgs maps, associativity of contraction
identifies the Higgs action on $U$ with symmetric multiplication
as in \eqref{eq:higgs-action-compatibility}; the constant rescaling
in Lemma~\ref{lem:symmetric-higgs} gives the standard
symmetric-power action. This proves the Higgs compatibility on
$X_{\rm reg}$.

The morphism $\phi$ is an isomorphism over every codimension-one
point of $X$. Thus the determinant Weil divisor of
$\overline{L^p}_X$ is the pushforward of that of $(L^p)^{\vee\vee}$.
The projection formula for $K_X$, which is $\mathbb Q$-Cartier,
gives
\[
 c_1(\overline{L^p}_X)\cdot K_X^{b-1}
 =c_1(L^p)\cdot H^{b-1}.
\]
Summing over $p$ and using $c_1(\cL)H^{b-1}=0$ proves
\eqref{eq:descended-total-degree-zero}.
\end{proof}

\subsection{Surface sections}

Assume $b\geq3$. Choose $s>0$ sufficiently divisible so that
$sK_X$ is Cartier and very ample, and take general divisors
\[
 H_1,\ldots,H_{b-2}\in |sK_X|
\]
such that
\begin{equation}\label{eq:surface-section}
 Y:=H_1\cap\cdots\cap H_{b-2}
\end{equation}
is a smooth projective surface in $X_{\rm reg}$; this is possible
since $X_{\rm sing}$ is finite. Take $s$ large enough for $Y$ to
compute the Miyaoka--Yau intersection number of $X$ as in
\cite[Section~3 and Theorem~5]{Cadorel}. Via
$S\setminus D\simeq X_{\rm reg}$, regard $Y$ also as a surface
in $S\setminus D$.

\begin{lemma}
\label{lem:surface-flatness}
The Higgs bundle $\cG_X|_Y$ underlies a polarized
flat bundle on $Y$, and
\begin{equation}\label{eq:surface-chern-vanishing}
 c_1(\cG_X|_Y)=0,
 \qquad
 \ch_2(\cG_X|_Y)=0
\end{equation}
in $H^2(Y,\mathbb Q)$ and $H^4(Y,\mathbb Q)$, respectively.
\end{lemma}

\begin{proof}
Put $F_Y:=\cG_X|_Y$. Proposition~\ref{prop:reflexive-descent}
identifies its graded pieces and Higgs action with the restriction
of the symmetric-power system on $U$ via the iterated
isomorphisms \eqref{eq:upstairs-open-symmetric}. In particular,
$F_Y$ is locally free. Choose $Y$ generally so that $Y\cap Z$ is
finite and $E|_{Y\setminus Z}$ is simple normal crossing
(by Bertini on the finitely many boundary strata), and so that
$Y$ meets the full-rank locus of the ambient morphism. On
$Y\setminus Z$ the inclusions of the $L^p$ into the zero-index
Hodge terms extend from the locally free locus by reflexivity
before restriction to $Y$. They give a generically injective
morphism of graded logarithmic Higgs bundles
\[
 F_Y|_{Y\setminus Z}\longrightarrow\cH_0|_{Y\setminus Z}.
\]
Here the ambient canonical parabolic Higgs bundle restricts to
that of the restricted pure variation because $Y$ meets the strata
transversally: Deligne lattices commute with such restrictions,
and the extended Hodge filtrations are subbundles
\cite[Theorem~A]{DengNilpotent}, as in
Lemma~\ref{lem:boundary-flat-splitting}. The restricted Higgs
fields are composed with the natural maps from the ambient
(logarithmic) cotangent bundles to those of $Y$. The Higgs field of $F_Y$
is holomorphic on all of $Y$, since $Y\cap D=\varnothing$.
The projection formula and \eqref{eq:descended-total-degree-zero}
give
\[
 c_1(F_Y)\cdot (sK_X|_Y)
 =s^{b-1}c_1(\cG_X)\cdot K_X^{b-1}=0.
\]
Apply Lemma~\ref{lem:boundary-removal} to the smooth projective
surface $Y$ with ample polarization $sK_X|_Y$, empty $D_0$,
$E_0=E|_Y$ and $Z_0=Y\cap Z$. It gives the polarized flat summand
and the rational Chern-class vanishings \eqref{eq:surface-chern-vanishing}.
\end{proof}

\subsection{Miyaoka--Yau equality}

The preceding descent and surface construction reduce the problem to
a Chern-class computation. We now carry it out and apply Cadorel's
uniformization theorem.

\begin{proof}[Proof of Theorem~\ref{thm:intro-nefbig-ball}]
On the surface $Y$ from \eqref{eq:surface-section}, put
$T=\mathscr T_X|_Y=T_{X_{\rm reg}}|_Y$ and $M=\overline L_X|_Y$.
Proposition~\ref{prop:reflexive-descent} gives
$\cG_X|_Y\simeq M\otimes\Sym^N(\cO_Y\oplus T)$.
Lemma~\ref{lem:surface-flatness} makes its first and second Chern
characters zero. Hence $\Delta(\cG_X|_Y)=0$. Applying
\eqref{eq:symmetric-discriminant} with $N\geq1$ gives
\begin{equation}\label{eq:canonical-model-MY-equality}
 2(b+1)c_2(T)-b c_1(T)^2=0.
\end{equation}
By \cite[Definition~3.1]{Cadorel}, integrating this identity on
$Y$ and dividing by $s^{b-2}$ computes the Miyaoka--Yau
characteristic number $\Delta_{\rm MY}(X)$; thus it is zero.

The morphism $\phi$ is a log resolution, since $S$ is smooth,
$D$ is simple normal crossing and $\phi$ is an isomorphism over
$X_{\rm reg}$. As noted at the beginning of the section, the
crepant equality $K_S+D=\phi^*K_X$ makes $(X,0)$ log canonical
and gives discrepancy $-1$ for every exceptional prime on this
resolution. The singularities are isolated by hypothesis and
$K_X$ is ample. If $X_{\rm sing}\neq\varnothing$, all hypotheses
of \cite[Theorem~2]{Cadorel} are now satisfied, and it follows that
$X_{\rm reg}\simeq\bbB^b/\Gamma$, with $X$ its Baily--Borel--Mok
compactification. If $X$ is smooth, $D=\varnothing$ and $\phi$ is
an isomorphism, so $H$ is ample and Corollary~\ref{cor:intro-ball}
applies. In either case $\Gamma$ is a torsion-free lattice in $PU(b,1)$, and $S\setminus D\simeq X_{\rm reg}$.
\end{proof}

\begin{remark}\label{rem:cgt-boundary}
In \cite[\S5.7.2]{CostantiniGrebTamborini}, the difficulty in deriving
the logarithmic Miyaoka--Yau equality from the Arakelov and length
equalities in the noncompact case is that the Higgs subsystem generated
by $\det\cE^{1,0}$ and its saturation can differ along the boundary.
In the setting of Theorem~\ref{thm:intro-nefbig-ball}, the divisorial
defects of the iterated Higgs maps have zero $H$-degree and are supported
on the exceptional boundary by Lemma~\ref{lem:exceptional-defects}.
The symmetric-power description is consequently recovered on
$X_{\rm reg}$ after reflexive descent. Since $b\geq3$ and $\phi(D)$
is finite, general complete-intersection surfaces in $X$ avoid
$\phi(D)$. The vanishing of Chern classes on these surfaces gives
the Miyaoka--Yau equality on $X$. This argument uses the contraction to a
model with isolated singularities, whereas the noncompact case of
\cite[Theorem~1.2]{CostantiniGrebTamborini} concerns orbifold surface
pairs and is treated there by a totally geodesic embedding argument.
\end{remark}

\begin{remark}
\label{rem:nefbig-ball-model}
Smooth toroidal compactifications of noncompact finite-volume ball
quotients provide examples of Theorem~\ref{thm:intro-nefbig-ball}.
Let
\[
 U=\bbB^b/\Gamma,
 \qquad b\geq3,
\]
where $\Gamma$ is torsion-free and all its parabolic elements are unipotent. Neat arithmetic unitary lattices provide examples.
Let $(S,D)$ be the smooth toroidal compactification, and
write $U^{\rm BBM}$ for the Baily--Borel--Mok compactification
of $U$. Put
\[
 \phi:S\longrightarrow X=U^{\rm BBM}
\]
for the contraction to this minimal compactification. The boundary $D$ is
a disjoint union of smooth abelian $(b-1)$-folds, one for each cusp, and
$\phi$ contracts these components to the finitely many cusp points.
The divisor $K_S+D$ is nef and big and is the pullback
of an ample $\mathbb Q$-Cartier divisor on $X$; see
\cite[Section~2]{BakkerTsimerman},
\cite[Proposition~2.1]{DiCerboDiCerbo} and
\cite[Sections~3--4]{MumfordProportionality}. For a neat lattice,
$K_S+D=\phi^*K_X$, and each exceptional prime divisor has discrepancy
$-1$; see \cite[Introduction]{Cadorel}.

For PEL-type (polarization, endomorphism, and level-structure)
unitary Shimura ball quotients, the uniformizing variation occurs in
the weight-one variation of the universal abelian scheme after passage
to a sufficiently fine level. Its $N$-th
symmetric power satisfies
\[
 c_1(L)(K_S+D)^{b-1}
 =\frac{N}{b+1}(K_S+D)^b
\]
and has the maximal graded ranks of
Lemma~\ref{lem:exceptional-defects}; see Remark~\ref{rem:sharpness}
and \cite[Section~7]{ViehwegZuo}. At a sufficiently fine neat level,
the cusp monodromies are unipotent. The uniformizing variation is
defined on $S\setminus D$ and its canonical Higgs bundle has Higgs
field logarithmic along $D$. The geometric and Hodge-theoretic
hypotheses of Theorem~\ref{thm:intro-nefbig-ball} are therefore
realized by these noncompact ball quotients.

\end{remark}


\section{Applications to pluricanonical direct images}\label{sec:applications}

We apply Theorem~\ref{thm:intro-main} to families and their
pluricanonical direct images. We first recall the standard codimension-one semistability condition
used in Theorems~\ref{thm:intro-apps}
and~\ref{thm:intro-canonical} (see \cite[Definition~2.1]{LTZ}).

\begin{definition}\label{def:semistable-codim-one}
Let $f:X\to S$ be a surjective projective morphism between smooth
varieties, and let $D\subset S$ be a reduced simple normal crossing
divisor such that $f$ is smooth over $S\setminus D$.
We say that $f$ is \emph{semistable in codimension one} (with respect
to $D$) if there exists a Zariski open subset $S_0\subset S$
containing $S\setminus D$, with
$\codim_S(S\setminus S_0)\geq2$, such that, writing
$D_0=D\cap S_0$ and $f_0:X_0=f^{-1}(S_0)\to S_0$, the following
conditions hold:
\begin{enumerate}[label=\textup{(\roman*)}, leftmargin=*]
\item $f_0$ is flat and $D_0$ is smooth (not necessarily connected);
\item $f_0^*D_0$ is a reduced simple normal crossing divisor on $X_0$,
and, for each irreducible component $D_{0,i}$ of $D_0$, the irreducible
components of $f_0^*D_{0,i}$ and all their nonempty intersections
are smooth over $D_{0,i}$.
\end{enumerate}
\end{definition}

\begin{corollary}
\label{cor:strengthened-213}
Let $S$ be a smooth projective variety, and let
$D\subset S$ be a reduced simple normal crossing divisor.
Let $f:(X,\Delta)\to S$ be a projective morphism, where
$(X,\Delta)$ is a simple normal crossing pair with $\Delta$ an effective
$\mathbb Q$-divisor having coefficients in $[0,1]$. Assume that $f$ is a
simple normal crossing family over $S\setminus D$ and that no irreducible
component of $f^{-1}(D)$ is contained in $\operatorname{Supp}\Delta$.
Put $b=\dim S$, $n=\dim X-\dim S$ and $H=K_S+D$.

Let $\mathscr M$ be a torsion-free coherent sheaf of rank one on $S$.
Suppose that, for some integer $k\geq 1$ with $k\Delta$ integral,
there is a nonzero morphism
\[
\mathscr M^{\otimes k}\longrightarrow
f_*\mathcal O_X(kK_{X/S}+k\Delta).
\]
If $H$ is nef, then
\[
(c_1(\mathscr M)-D)H^{b-1}
\leq
\frac{n}{b+1}H^b.
\]
\end{corollary}

\begin{proof}
By \cite[Theorem~2.12]{ShentuGSB}, the given morphism
yields an admissible variation of mixed Hodge structure
whose lower canonical Higgs bundle contains $\mathscr M(-D)$ in its
highest Hodge term. The Higgs field on the generated subsheaf is
logarithmic along $D$, and the Hodge length is at most $n$.
Passing to the appropriate weight-graded piece,
we may apply Theorem~\ref{thm:intro-main} with $N=n$
to obtain
\[
(c_1(\mathscr M)-D)H^{b-1}
\leq \frac{n}{b+1}H^b.\]
\end{proof}

\subsection{Cyclic covers in codimension one}

We recall the classical Viehweg--Zuo cyclic-cover construction and
record two consequences needed below: extension of the cyclic-root
input without a boundary twist, and control of its generated Higgs
subsystem by the iterated Kodaira--Spencer maps of the original family.
For the comparison construction, see
\cite[Lemmas~4.4 and 4.6]{ViehwegZuoBaseSpaces} and
\cite[Proposition~2.4]{LuYangZuoStrict}; we use Shentu's formulation
\cite[Theorem~2.12]{ShentuGSB} for the lower canonical extension.

Let $p:V\to S$ be a projective morphism between smooth varieties,
of relative dimension $q\geq1$, with connected fibers and smooth
over $U=S\setminus D$.
Suppose that a line bundle $A$ on $S$ admits a nonzero morphism
\begin{equation}\label{eq:root-input}
 A^{\otimes k}\longrightarrow(p_*\omega_{V/S}^{\otimes k})^{\vee\vee}.
\end{equation}
Over a big open subset of $S$, this gives a section $s$ of
$(\omega_{V/S}\otimes p^*A^{-1})^{\otimes k}$. For a local frame $a$
of $A$, write $s_a$ for the corresponding relative $k$-canonical
form. On the open set in $U$ where the section is defined, put
\begin{equation}\label{eq:area-integral}
 I_s(a)(x):=\int_{V_x}|s_a|^{2/k},
\end{equation}
where the density associated with $\phi(dz_1\wedge\cdots\wedge dz_q)^k$
in local fiber coordinates is
\[
 |\phi|^{2/k}\bigwedge_{j=1}^q
 \left(\frac{\sqrt{-1}}{2}dz_j\wedge d\bar z_j\right).
\]

\begin{lemma}\label{lem:lossless-root}
Assume that near a general point of each component of $D$, with local
equation $t=0$, the integral in \eqref{eq:area-integral} satisfies
\begin{equation}\label{eq:root-growth}
 I_s(a)=O\bigl((1+|\log|t||)^c\bigr)
\end{equation}
for some $c\geq0$, locally uniformly in the remaining base coordinates.
Then there is an effective polarized pure variation
of Hodge structure of weight $q$ on a dense open subset of $U$, whose
lower canonical Higgs bundle contains $A$ in its highest Hodge term,
with the Higgs field on the generated subsheaf logarithmic along $D$
as in Section~\ref{sec:hodge-setup}.
If $p$ is semistable in codimension one, \eqref{eq:root-growth}
holds with $c=q$.
\end{lemma}

\begin{proof}
Write $Q=p_*\omega_{V/S}^{\otimes k}$ and choose an ideal sheaf
$I\subset\cO_S$ annihilating $Q^{\vee\vee}/Q$. Its zero locus has
codimension at least two, and $I^k\subset I$ gives a nonzero map
$(A\otimes I)^{\otimes k}\to Q$. Apply the classical cyclic-cover
construction in the form of \cite[Theorem~2.12]{ShentuGSB}, with empty
boundary on the total space; see also
\cite[Theorem~4.1]{ShentuStratified} and
\cite[Proposition~2.4]{LuYangZuoStrict} for the construction with a
possibly singular branch divisor. Over a big open subset of the base,
resolve the normalization of the cyclic cover defined by $s$ in
$\omega_{V/S}\otimes p^*A^{-1}$, retaining all components.
After enlarging $E\supset D$, the resulting morphism
$g:\widetilde V\to S\setminus E$ is smooth and projective. We use the
pure weight-$q$ variation $R^qg_*\mathbb R$, polarized via the
Lefschetz decomposition for a relative polarization.

For a local frame $a$ of $A$, let $\alpha_a$ be the relative top form
on the cover obtained from the tautological root of $s_a$.
The comparison construction of
\cite[Lemmas~4.2 and 4.3]{ShentuStratified} extends the corresponding
map from $A(-D)$ to the lower canonical extension, with all Higgs
iterates having logarithmic poles only along $D$. The Hodge metric
identifies the extension of the untwisted input as follows.

With the integral normalization of the Hodge norm on top forms,
change of variables under the degree-$k$ cover gives
\begin{equation}\label{eq:root-hodge-norm}
 \|\alpha_a\|_{\rm Hod}^2=kI_s(a).
\end{equation}
Indeed, if $s_a=\phi(dz_1\wedge\cdots\wedge dz_q)^k$, the root
form has coefficient $u$ with $u^k=\phi$; the branch and exceptional
loci have measure zero on the general smooth fibers.
By \eqref{eq:root-growth}, near a general point of $D$ the norm of
$\alpha_a$ is $O(|t|^{-\epsilon})$ for every $\epsilon>0$. The
Hodge-metric description of the zero-index parabolic lattice
(\cite[Definition~2.7 and Theorem~2.8]{ShentuGSB}; see also
\cite[Theorem~A]{DengNilpotent} and \cite{Simpson}) therefore places
$\alpha_a$ in the highest Hodge term of the lower canonical extension.
This criterion may be checked on transverse disks. Along $D$ the
ambient Higgs field is logarithmic, and along $E\setminus D$ the
comparison for $A(-D)$ applies unchanged. Consequently the map
$A\to\widetilde{\mathcal H}^{q}$ and all its iterates
\[
 A\otimes\Sym^j T_S(-\log D)\longrightarrow
 \widetilde{\mathcal H}^{q-j}
\]
are regular in codimension one. After deleting a codimension-two
subset, their images give the asserted Higgs subsystem, by
integrability of the Higgs field.

Finally, suppose that $p$ is semistable in codimension one. On a
transverse disk at a general point of $D$, the total space is smooth
and the central fiber $V_0$ is a reduced simple normal crossing divisor,
so $\operatorname{lct}(V_\Delta,V_0)=1$, where $V_\Delta$ is the
restriction of $V$ to the disk. The $L^{2/k}$ integral estimate in
the proof of \cite[Theorem~1.1(1), \S4, p.~777]{TakayamaNS} gives
$I_s(a)=O((1+|\log|t||)^q)$. To see the locally uniform version
along $D$, the same estimate in semistable coordinates
$x_1\cdots x_j=t$, with $j\leq q+1$, integrates a bounded
coefficient against $j-1$ logarithmic area factors, each contributing
$O(1+|\log|t||)$; see \cite[Lemma~4.3]{TakayamaNS}.
Properness gives finitely many such charts with uniformly bounded
coefficients near the chosen base point. This proves
\eqref{eq:root-growth} with $c=q$.
\end{proof}

\begin{lemma}\label{lem:ks-length}
Let $\cL$ be the Higgs subsystem generated by a cyclic-root input as in
Lemma~\ref{lem:lossless-root}. Then
\[
 \rk L^1\leq v_p,\qquad m\leq\ell_p,
\]
where $v_p$ and $\ell_p$ are defined as in Section~1 for the smooth
family $p$. If $p$ is obtained by resolving the component of the
$t$-fold self-fiber product of $f$ dominating $S$, with the resolution
an isomorphism over $U$, then
\begin{equation}\label{eq:product-ks-length}
 v_p=v_f,\qquad \ell_p=t\ell_f.
\end{equation}
\end{lemma}

\begin{proof}
On a dense open set where both families are smooth, the classical
Viehweg--Zuo comparison morphism
(\cite[Lemma~4.4]{ViehwegZuoBaseSpaces};
\cite[Proposition~2.4]{LuYangZuoStrict}) is
\[
 \rho^{q-j,j}:A\otimes\cF^{q-j,j}\longrightarrow
 \mathcal H_g^{q-j,j},\qquad
 \cF^{q-j,j}=R^jp_*(\Omega^{q-j}_{V/S}\otimes\omega_{V/S}^{-1})
 \simeq R^jp_*\bigwedge^j T_{V/S}.
\]
It commutes with the Higgs fields and sends the unit of
$\cF^{q,0}=\cO_S$ (after twisting by $A$) to the cyclic-root input.
Thus the iterated Higgs action on $A$ factors as
\[
 A\otimes\Sym^j T_S
 \xrightarrow{\,1\otimes\tau_p^{(j)}\,}
 A\otimes R^jp_*\bigwedge^j T_{V/S}
 \xrightarrow{\,\rho^{q-j,j}\,}\mathcal H_g^{q-j,j},
\]
where $\tau_p^{(j)}$ is the $j$-fold Kodaira--Spencer map of $p$
on this open set. This gives $\rk L^1\leq v_p$ and
$m\leq\ell_p$; cf.~\cite[\S4.1]{ZuoNegativity} for the length
inequality under a comparison morphism.

For the $t$-fold self-fiber product, the Kodaira--Spencer class of a
base tangent vector $\xi$ is the sum $\sum_{i=1}^t\kappa_i(\xi)$
of the pullbacks of the class $\kappa_f(\xi)$ from the factors.
The K\"unneth decomposition in degree one gives $v_p=v_f$.
Put $d=\ell_f$. Every term of a product of more than $td$
Kodaira--Spencer classes vanishes, since one factor receives more
than $d$ classes. Hence $\ell_p\leq td$.
Conversely, on a general fiber $F$, polarization of the symmetric
$d$-linear map in characteristic zero gives a tangent vector $\xi$
with $\kappa_f(\xi)^d\neq0$ (with the unit convention if $d=0$).
By the cup and exterior products and the K\"unneth decomposition,
\[
 \left(\sum_{i=1}^t\kappa_i(\xi)\right)^{td}
 =\frac{(td)!}{(d!)^t}\bigotimes_{i=1}^t\kappa_f(\xi)^d\neq0
\]
in the summand $\bigotimes_{i=1}^t H^d(F,\bigwedge^d T_F)$,
where degree-$(1,1)$ classes commute under the cup and exterior
products. This proves $\ell_p=td$ and completes the proof of
\eqref{eq:product-ks-length}.
\end{proof}

\subsection{The geometric Arakelov inequality and equality}

\begin{proposition}\label{prop:semistable-tensor}
Let $f:X\to S$ satisfy the hypotheses of Theorem~\ref{thm:intro-apps}.
For integers $k,r\geq1$, let
\[
 W\subset\bigl((f_*\omega_{X/S}^{\otimes k})^{\otimes r}\bigr)^{\vee\vee}
\]
be a coherent subsheaf of positive rank $l$. Then
\begin{equation}\label{eq:tensor-effective-bound}
 c_1(W)H^{b-1}\leq klr\lambda_f H^b
 \leq\frac{klrn}{b+1}H^b.
\end{equation}
Moreover, $B=\det W$ embeds into the highest Hodge term of the lower
canonical extension of a polarized pure variation of weight $klrn$,
as in Section~\ref{sec:hodge-setup}.
\end{proposition}

\begin{proof}
Put $\cE=f_*\omega_{X/S}^{\otimes k}$ and $t=klr$. On a big open
subset of $S$, the determinant inclusion followed by its $k$-th
tensor power yields
\[
 B^{\otimes k}\longrightarrow\cE^{\otimes t}.
\]
The classical Viehweg fiber-product trick, in the form of the
reflexive fiber-product identity \cite[Corollary~2.5 and
Lemma~3.3]{LTZ}, then gives a nonzero map
\[
 B^{\otimes k}\longrightarrow
 (h_{t*}\omega_{Y_t/S}^{\otimes k})^{\vee\vee},
\]
where $h_t:Y_t\to S$ is obtained from a projective resolution of the
unique component of the $t$-fold self-fiber product dominating $S$,
chosen to be an isomorphism over $U$. Its relative dimension is $tn=klrn$.

We check \eqref{eq:root-growth} for this map. At a general point of
$D$, the sheaf $\cE$ is locally free. In a local frame of $B$, the
above map is a finite sum of external tensor products of regular
relative $k$-canonical forms on $X$, with locally bounded
coefficients. For any finite collection of complex numbers $z_i$,
$|\sum_i z_i|^{2/k}\leq C\sum_i|z_i|^{2/k}$ with a constant depending
only on $k$ and the number of summands. By Fubini's theorem and the
semistable estimate in Lemma~\ref{lem:lossless-root}, its integral
norm is $O((1+|\log|t_0||)^{tn})$, where $t_0=0$ is a local
equation of $D$. Here we use the product description on the smooth
fibers, so no semistable reduction of $Y_t$ is needed for this estimate.

Lemma~\ref{lem:lossless-root} gives the asserted rank-one input $B$.
Theorem~\ref{thm:intro-main} applies with $N=tn$. If $H$ is nef but
not big, its right-hand side is zero and \eqref{eq:tensor-effective-bound}
follows. If $H$ is nef and big, Lemma~\ref{lem:ks-length} gives
$e\leq v_f$ and $m\leq t\ell_f$. By
Corollary~\ref{cor:effective-hodge-bound},
\[
 c_1(B)H^{b-1}\leq\frac{em}{b(e+1)}H^b
 \leq\frac{v_f t\ell_f}{b(v_f+1)}H^b.
\]
Since $c_1(B)=c_1(W)$ and $t=klr$, this proves the proposition.
\end{proof}

\begin{proof}[Proof of Theorem~\ref{thm:intro-apps}]
Apply Proposition~\ref{prop:semistable-tensor} to
$W\subset(f_*\omega_{X/S}^{\otimes\nu})^{\vee\vee}$ with $k=\nu$ and $r=1$,
and divide \eqref{eq:tensor-effective-bound} by $l=\rk W$.
\end{proof}

\begin{proof}[Proof of Theorem~\ref{thm:geometric-equality}]
Since $H^b>0$, equality in \eqref{eq:viehweg-zuo-higher} gives
$v_f=b$ and $\ell_f=n$. Put $l=\rk W$ and $B=(\bigwedge^l W)^{\vee\vee}$.
Proposition~\ref{prop:semistable-tensor} embeds $B$ into the highest
Hodge term of a pure variation of weight $N=l\nu n$, and \eqref{eq:geometric-equality}
gives
\[
 c_1(B)H^{b-1}=\frac{N}{b+1}H^b.
\]
Corollary~\ref{cor:intro-ball} gives $D=\varnothing$ and compact ball
uniformization. The numerical equivalence in
Remark~\ref{rem:equality-numerical} gives
$c_1(B)\equiv NK_S/(b+1)$, as claimed.
\end{proof}

\begin{corollary}\label{cor:geometric-nefbig}
Assume the hypotheses of Theorem~\ref{thm:intro-apps} with $b\geq3$,
and suppose that $H$ is semiample and its associated birational
contraction satisfies \textup{(i)} and \textup{(ii)} of
Theorem~\ref{thm:intro-nefbig-ball}. If equality holds in
\eqref{eq:geometric-equality}, then $S\setminus D$ is a finite-volume
ball quotient and the contracted variety is its Baily--Borel--Mok
compactification.
\end{corollary}

\begin{proof}
Use the determinant input of Proposition~\ref{prop:semistable-tensor}
and apply Theorem~\ref{thm:intro-nefbig-ball} with $N=\nu n\rk W$.
\end{proof}

\begin{remark}\label{rem:viehweg-zuo-curve}

\begin{itemize}
\item [(1)] For a curve base, Theorem~\ref{thm:intro-apps} gives
\begin{equation}\label{eq:viehweg-zuo-curve}
 \frac{\deg W}{\rk W}
 \leq \frac{\nu n}{2}\deg\Omega_S^1(\log D),
\end{equation}
recovering the Viehweg--Zuo inequality for subsheaves of
pluricanonical direct images
\cite{ViehwegZuoNumerical,MoellerViehwegZuoSpecial}.

\item [(2)] For higher-dimensional bases, compare
\eqref{eq:viehweg-zuo-higher} with the estimate of
Lu--Tan--Zuo \cite[Proposition~1]{LTZ}. Under their hypotheses,
including semiampleness of $H$ and of the canonical bundles of the
smooth fibers, and generic finiteness of the moduli map, they prove
for $\nu\geq2$ and a saturated
subsheaf $\mathcal K_\nu\subset
(f_*\omega_{X/S}^{\otimes\nu})^{\vee\vee}$ that
\[
 \mu_H(\mathcal K_\nu)
 \leq \nu n\,\rho\,
 \mu_H\bigl(\Omega_S^1(\log D)\bigr),
 \qquad \rho\leq1.
\]
Since $\mu_H(\Omega_S^1(\log D))=H^b/b$, the bound $\rho\leq1$
gives $\mu_H(\mathcal K_\nu)\leq (\nu n/b)H^b$.
Equation~\eqref{eq:viehweg-zuo-higher} gives
\[
 \mu_H(W)\leq \frac{\nu n}{b+1}H^b
 =\nu n\,\frac{b}{b+1}\,
  \mu_H\bigl(\Omega_S^1(\log D)\bigr).
\]
The coefficient $b/(b+1)$ also occurs in \cite[Remark~2]{LTZ}
for generalized Hilbert modular bases.
Theorem~\ref{thm:intro-apps} assumes semistability in codimension one,
but not semiampleness of $H$ or of the canonical bundles of the smooth
fibers, nor generic finiteness of the moduli map. It applies to all
$\nu\geq1$ and arbitrary coherent subsheaves.
The comparison extends to subsheaves of the reflexive hull,
since intersecting such a subsheaf with
$f_*\omega_{X/S}^{\otimes\nu}$ preserves its rank and first
Chern class.
\end{itemize}

\end{remark}


\subsection{The metric of the equality line}\label{sec:equality-metric}

We normalize the complex hyperbolic metric on $\bbB^b$ to have
holomorphic sectional curvature $-4$. If $S=\bbB^b/\Gamma$, let
$h_{K_S}$ be the metric on $K_S$ induced by this metric.

\begin{lemma}\label{lem:ball-equality-metric}
Under the hypotheses of Theorem~\ref{thm:intro-equality}, put
$A=\overline L$ and give the numerically trivial line bundle
$T=A^{\otimes(b+1)}\otimes K_S^{-N}$ a unitary flat metric $h_T$.
Then the Hodge metric on the highest line of the equality variation
is a positive constant multiple of
\begin{equation}\label{eq:ball-line-metric}
 h_A=(h_{K_S}^{N}h_T)^{1/(b+1)}.
\end{equation}
After a finite \'etale cover, the equality variation is the $N$-th
symmetric power of the uniformizing variation tensored with a unitary
rank-one variation; the corresponding Hodge metrics agree up to a
positive constant.
\end{lemma}

\begin{proof}
By Corollary~\ref{cor:intro-ball}, $S$ is a compact ball quotient.
After a finite \'etale cover the lattice lifts to $SU(b,1)$: indeed,
by Selberg's lemma its inverse image in $SU(b,1)$ has a torsion-free
subgroup of finite index, which meets the finite center trivially.
On this cover the standard complex uniformizing variation $\mathbb U$
with Hodge ranks $(1,b)$ has highest line $A_0$ satisfying
$A_0^{\otimes(b+1)}\simeq K_S$, and Higgs bundle
$A_0\otimes(\cO_S\oplus T_S,\vartheta)$, in the notation of
Lemma~\ref{lem:symmetric-higgs}. We denote pullbacks by the same symbols.
By Remark~\ref{rem:equality-numerical}, $c_1(A)\equiv NK_S/(b+1)$.
Thus the line $P=A\otimes A_0^{-N}$ is
numerically trivial and admits a unitary flat metric. By
Lemma~\ref{lem:symmetric-higgs}, the equality Higgs bundle is
\[
 (P,0)\otimes\Sym^N(A_0\otimes(\cO_S\oplus T_S,\vartheta)).
\]
The symmetric-power uniformizing representation is irreducible:
Borel density \cite{BorelDensity} makes the lifted lattice
Zariski dense in $SU(b,1)$ as a real algebraic group, whose
complexification is $SL_{b+1}(\mathbb C)$; the symmetric power of
the (dual) standard complex representation is irreducible.
The corresponding stable Higgs bundle has harmonic metric unique
up to a positive constant by compact nonabelian Hodge theory
\cite{Simpson1988,SimpsonHiggs}. The tensor product of the unitary metric
on $P$ and the symmetric-power Hodge metric on $\mathbb U$ therefore
agrees with the metric of the equality variation up to a constant.

In ball coordinates $z=(z_1,\ldots,z_b)$, the squared Hodge norm of
the standard holomorphic frame of $A_0$ is $1-\|z\|^2$, and the
squared norm of $dz_1\wedge\cdots\wedge dz_b$ for $h_{K_S}$ is a
constant multiple of $(1-\|z\|^2)^{b+1}$. Thus the $(b+1)$-st power
of the metric on the highest Hodge line of the symmetric-power model differs from
$h_{K_S}^N$ by a unitary metric on $T$. Any two unitary flat metrics
on the same line bundle over the compact base differ by a positive
constant. This proves \eqref{eq:ball-line-metric} on the finite
cover and hence on $S$.
\end{proof}

\begin{corollary}\label{cor:ball-root-norm}
Let $p:V\to S$ be a smooth projective family with connected fibers
of dimension $q\geq1$, where $S$ is smooth projective of dimension
$b\geq2$ and $K_S$
is ample. Suppose that a line bundle $A$ satisfies
\[
 c_1(A)K_S^{b-1}=\frac{q}{b+1}K_S^b
\]
and that for some $k\geq1$ there is a nonzero section
$s\in H^0(V,(\omega_{V/S}\otimes p^*A^{-1})^{\otimes k})$.
Then $S$ is a compact ball quotient and, with $h_A$ given by
\eqref{eq:ball-line-metric} for $N=q$, there is a constant $c_s>0$
such that
\begin{equation}\label{eq:ball-area-equality}
 \int_{V_x}|s_a|^{2/k}=c_s h_A(a,a)(x)
\end{equation}
for every $x\in S$ and every local frame $a$ of $A$.
\end{corollary}

\begin{proof}
By Lemma~\ref{lem:lossless-root}, with $D=\varnothing$, the root
form embeds $A$ into the highest Hodge term of a pure variation of weight $q$. The
assumed equality gives the harmonic direct summand of
Lemma~\ref{lem:global-splitting} and compact ball uniformization.
By Lemma~\ref{lem:ball-equality-metric}, the squared Hodge norm of the
root form is a positive constant multiple of $h_A(a,a)$. Equation
\eqref{eq:root-hodge-norm} proves \eqref{eq:ball-area-equality} over
the smooth locus of the resolved cyclic-cover family. The integral
on the left is continuous on $S$, by local smooth trivializations
of the proper smooth family and continuity of the density.
The identity therefore holds everywhere.
\end{proof}

\section{Canonical class and volume inequalities}
\label{sec:canonical}

We prove Theorem~\ref{thm:intro-canonical} on the relative canonical
model by the pluricanonical limit of \cite{LTZ}.

Let $f:X\to S$ satisfy Theorem~\ref{thm:intro-canonical}.
By \cite[Theorem~3.3]{FujinoDirect}, $X$ admits a good minimal model
$f_{\min}:X_{\min}\to S$ over $S$.
Since $K_{X_{\min}/S}$ is semiample over $S$ and the
geometric generic fiber is of general type, the relative
canonical ring defines the canonical contraction
$\pi:X_{\min}\to Y=X_{\rm can}$ over $S$, with
$g:Y\to S$ and $K_{Y/S}$ a $g$-ample $\mathbb Q$-Cartier
divisor. For sufficiently divisible $k$, birational
invariance of pluricanonical sections along the relative minimal
model program gives
\[
 f_*\omega_{X/S}^k\simeq f_{\min *}\cO_{X_{\min}}(kK_{X_{\min}/S}).
\]
By construction of the canonical contraction,
$\cO_{X_{\min}}(kK_{X_{\min}/S})\simeq\pi^*\cO_Y(kK_{Y/S})$
and $\pi_*\cO_{X_{\min}}=\cO_Y$. The projection formula therefore gives
\begin{equation}\label{eq:canonical-direct-image}
 \cE_k:=f_*\omega_{X/S}^k\simeq g_*\cO_Y(kK_{Y/S}).
\end{equation}

Choose $r>0$ with $rK_{Y/S}$ Cartier, and let $k$ tend to infinity
through sufficiently divisible multiples of $r$. Since $K_{Y/S}$ is
relatively ample, relative Serre vanishing gives
\[
 R^ig_*\cO_Y(kK_{Y/S})=0
 \qquad(i>0,\ k\gg0).
\]

For such $k$, apply singular Riemann--Roch in the operational Chow
ring of the smooth base $S$ \cite[Chapter~18]{Fulton}.
Here $\operatorname{td}(T_S)$ is the total Todd class of the tangent
bundle of $S$, and
$\tau_Y:G_0(Y)\to A_*(Y)_{\mathbb Q}$ is the singular
Riemann--Roch transformation from coherent-sheaf classes to rational
Chow homology, evaluated below on $[\cO_Y]$.
Since $kK_{Y/S}$ is Cartier,
\[
 \ch(\cE_k)\,\operatorname{td}(T_S)\cap[S]
 =
 g_*\!\left(e^{kK_{Y/S}}\cap\tau_Y(\cO_Y)\right),
\]
where the top-dimensional component of $\tau_Y(\cO_Y)$ is $[Y]$.
Thus the leading terms in rank and first Chern class come from
$g_*(K_{Y/S}^n\cap[Y])$ and $g_*(K_{Y/S}^{n+1}\cap[Y])$, respectively;
the Todd-class factor contributes only lower-order terms. On the
geometric generic fiber $F_{\rm can}$ of $g$, we have
$(K_{Y/S}|_{F_{\rm can}})^n=\vol(K_F)$.
Therefore,
\begin{equation}\label{eq:rank-asymptotic}
 r_k:=\rk\cE_k
 =
 \frac{k^n}{n!}\,\vol(K_F)+O(k^{n-1}),
\end{equation}
and, identifying codimension-one cycle classes with divisor classes,
in $N^1(S)_\mathbb Q$,
\begin{equation}\label{eq:c1-asymptotic}
 c_1(\cE_k)
 =
 \frac{k^{n+1}}{(n+1)!}\,
 g_*(K_{Y/S}^{n+1}\cap[Y])
 +O(k^n).
\end{equation}
The $O(k^n)$ term in this finite-dimensional numerical space is
understood componentwise after choosing a basis.


\begin{proof}[Proof of \eqref{eq:intro-canonical}]
For every sufficiently divisible $k$, apply
Theorem~\ref{thm:intro-apps} with $\nu=k$ and
$W=\cE_k=f_*\omega_{X/S}^k$. Hence
\[
 c_1(\cE_k)H^{b-1}
 \leq
 k r_k\lambda_fH^b.
\]
Divide by $k^{n+1}$ and apply
\eqref{eq:rank-asymptotic}--\eqref{eq:c1-asymptotic} to obtain
\[
 \frac1{(n+1)!}
 K_{Y/S}^{n+1}g^*H^{b-1}
 \leq
 \lambda_f
 \frac{\vol(K_F)}{n!}H^b.
\]
Multiplying by $(n+1)!$ and using $\lambda_f\leq n/(b+1)$ gives
\eqref{eq:intro-canonical} with the stated refinement.
\end{proof}

\begin{proof}[Proof of \eqref{eq:intro-volume}]
Assume that $K_{Y/S}$ is nef on $Y$. Set
\[
 d_{\rm tot}:=n+b,\qquad B:=g^*H,\qquad
 a_j:=K_{Y/S}^{d_{\rm tot}-j}B^j
 \quad(0\leq j\leq b).
\]
Then
\[
 a_b=\vol(K_F)H^b,
\]
and \eqref{eq:intro-canonical} gives
\[
 a_{b-1}
 \leq
 C a_b,
 \qquad
 C:=(n+1)\lambda_f.
\]
Taking global sections in \eqref{eq:canonical-direct-image} for
sufficiently divisible $k$ gives
\[
 \vol(K_{X/S})=\vol(K_{Y/S}).
\]
The inequality is trivial if $K_{Y/S}$ is not big. Otherwise $a_0>0$
and $a_b>0$, and log-concavity gives $a_j>0$ for all
$0\leq j\leq b$. The Khovanskii--Teissier inequalities
\cite[Example 1.6.4]{LazarsfeldI} give
\[
 a_j^2\geq a_{j-1}a_{j+1}.
\]
Therefore
\[
 \frac{a_{j-1}}{a_j}
 \leq
 \frac{a_j}{a_{j+1}}
 \leq
 \frac{a_{b-1}}{a_b}
 \leq C,
\]
and therefore
\[
 \vol(K_{X/S})=\vol(K_{Y/S})=K_{Y/S}^{n+b}=a_0
 =
 a_b\prod_{j=1}^{b}\frac{a_{j-1}}{a_j}
 \leq
 C^ba_b.
\]
\end{proof}

\begin{proof}[Proof of \eqref{eq:intro-canonical-nef} and
\eqref{eq:intro-volume-nef}]
Assume that $K_{X/S}$ is $f$-nef and $f$-big. For a sufficiently
large integer $a>1$, the divisor $aK_{X/S}$ is $f$-nef, and
$aK_{X/S}-K_X=(a-1)K_{X/S}-f^*K_S$ is $f$-nef and $f$-big.
The relative base-point-free theorem for the Kawamata log terminal
(klt) pair $(X,0)$
\cite[Theorem~3.24]{KollarMori} therefore gives
$f$-semiampleness of $K_{X/S}$. Hence the relative
canonical model is defined by a morphism
\[
 \pi:X\longrightarrow X_{\rm can}
\]
over $S$, and
\[
 K_{X/S}=\pi^*K_{X_{\rm can}/S}
\]
as $\mathbb Q$-Cartier divisors. Since $f=g\circ\pi$, the projection
formula gives
\[
 K_{X/S}^{n+1}\cdot f^*H^{b-1}
 =
 K_{X_{\rm can}/S}^{n+1}\cdot g^*H^{b-1}.
\]
Moreover, $K_F$ is nef and big on the geometric generic fiber, so
\[
 \vol(K_F)=K_F^n.
\]
Substituting these two identities into \eqref{eq:intro-canonical}
gives
\[
 K_{X/S}^{n+1}\cdot f^*H^{b-1}
 \leq
 (n+1)\lambda_f\,K_F^nH^b,
\]
which is \eqref{eq:intro-canonical-nef}.

If $K_{X/S}$ is nef on $X$, then $K_{Y/S}$ is nef on $Y$ by
$K_{X/S}=\pi^*K_{Y/S}$ and surjectivity of $\pi$ (each curve on
$Y$ is dominated by a curve on $X$). The already proved refined
volume inequality \eqref{eq:intro-volume}, together with
$\vol(K_F)=K_F^n$, gives \eqref{eq:intro-volume-nef}.
\end{proof}

\begin{remark}
For a curve base, the bound \eqref{eq:viehweg-zuo-curve} has the
classical Viehweg--Zuo coefficient; see
Remark~\ref{rem:viehweg-zuo-curve}. Its pluricanonical limit gives
\[
 K_{X_{\rm can}/S}^{n+1}
 \leq \frac{n(n+1)}2\,\vol(K_F)\deg\Omega_S^1(\log D),
\]
with the coefficient of \cite[Theorem~1.1]{LTZ}. For higher
base dimension, the constant in the volume bound of Lu--Tan--Zuo
\cite[Theorem~1.2]{LTZ} depends on the smallest positive integer $l_0$
for which $|l_0(K_S+D)|$ defines a birational map. In
\eqref{eq:intro-canonical}--\eqref{eq:intro-volume-nef}, the coefficient
$n(n+1)/(b+1)$ may be replaced by $(n+1)\lambda_f$.
\end{remark}

%


\end{document}